\documentclass[11pt]{amsart}
\usepackage{amsmath, amssymb, amsthm}
\usepackage{colonequals, mathtools}
\numberwithin{equation}{section}
\usepackage{graphicx}
\usepackage[T1]{fontenc}
\usepackage[margin=1in]{geometry}
\usepackage{tikz}
\selectcolormodel{gray}
\usetikzlibrary{calc}
\usetikzlibrary{arrows.meta,decorations.markings}
\theoremstyle{plain}
\newtheorem{theorem}{Theorem}[section]
\newtheorem{lemma}[theorem]{Lemma}

\newtheorem{definition}[theorem]{Definition}
\theoremstyle{remark}
\newtheorem{remark}[theorem]{Remark}
\newtheorem{example}[theorem]{Example}
\DeclareMathOperator{\diam}{diam}
\title{Geometric properties of images of a ball under incompressible Sobolev mappings}
\author{Jianpeng Li}
\address{
	School of Mathematical Sciences\\
	Beihang University\\
	No. 9, South 3rd Street, Shahe Higher Education Park\\
	Changping District, Beijing 102206\\
	P.R. China
}

\email{li\_jp@buaa.edu.cn}

\date{\today}

 \thanks{This work was supported by the National Natural Science Foundation of China (Grant No. 1230111) and the Beijing Natural Science Foundation Youth Science Fund Key Project (Grant No. JQ26002).}
 
\begin{document}
	
\begin{abstract}
	We investigate the geometry of image domains under incompressible Sobolev homeomorphisms of a ball. We obtain sharp regularity criteria for domains with inward and outward cusps, as well as for the von Koch snowflake. These results show that admissible boundaries can be quite wild and that the geometry of their singularities depends on the Sobolev exponent. In every dimension $n \geq 2$, we construct a domain with boundary of positive measure as the image of a ball under an incompressible $W^{1,n}$-homeomorphism, and prove that this is impossible when $p>n$. 
\end{abstract}

\maketitle

\section{Introduction}
Let $\Omega\subset\mathbb{R}^n$ be a domain. For $1\le p \le \infty$, a mapping $f\in W^{1,p}(\Omega;\mathbb{R}^n)$ is said to be incompressible if
\[
J_f(x)=\det Df(x)=1
\quad \text{for almost every } x\in\Omega.
\]

In nonlinear elasticity, a deformation is described by a mapping $f:\Omega\to\mathbb{R}^{n}$, where $\Omega$ represents the reference configuration of a material body and $f(\Omega)$ its deformed configuration. The deformation gradient $Df$ describes local changes in lengths, angles, and volume. For an incompressible material, the admissible deformations under sufficient regularity for the change of variables formula, express preservation of the volume of every material subregion. Global invertibility imposes a further constraint: distinct material points must remain distinct after deformation. Requiring $f$ to be a homeomorphism onto its image provides a natural mathematical formulation of this condition. Together, incompressibility and global invertibility describe deformations that preserve material volume and prevent interpenetration of matter. See \cite{Ball1977Convexity}, \cite{EvansGariepy1999PartialRegularity}, \cite{LeTallecOden1981Pressure} and \cite{LeDret1985Constitutive}.

These constraints lead to a geometric question: which configurations can an initially incompressible body attain through a global deformation? Taking a ball \(B\subset\mathbb{R}^{n}\) as the reference configuration, this amounts to studying the domains
generated by incompressible Sobolev homeomorphisms. Describing its possible images helps identify which geometric features are constrained by incompressibility and which may change substantially during deformation.
Although the Jacobian condition prescribes local volume change, it permits considerable freedom in the shape of the deformed body. 

A classical result underlying the study of volume-preserving mappings is due to Moser \cite{Moser}. He proved that any two smooth positive volume forms on a compact, connected, oriented manifold without boundary are related by a diffeomorphism whenever they have the same
total volume. More precisely, if $\omega_0$ and $\omega_1$ satisfy
$\int_M\omega_0=\int_M\omega_1$, then there exists a diffeomorphism
$\varphi:M\to M$ such that $\varphi^*\omega_1=\omega_0$. See also \cite{DM} for the same result for domains in $\mathbb R^n$.

Against this background, we investigate the geometry of domains arising as images of a ball under incompressible homeomorphisms $u\in W^{1,p}(B,\mathbb{R}^{n})$, where $1\leq p\leq\infty$. Our main results concern the geometric properties that these image domains can exhibit and how the range of possible geometries depends on the Sobolev exponent $p$. We show that the images could be quite wild.

In Section~3 and 4, with $\alpha>1$,  we study incompressible mappings from a ball $B\in \mathbb R^n $ to the domain $\Omega^\alpha$ that has an outward cusp and the domain $\Omega_\alpha$ that has an inward cusp, where

\[
\begin{aligned}
	\Omega^\alpha
	&= \bigl\{(s,x)\in\mathbb R\times\mathbb R^{n-1}:
	0<s<1,\ |x|<s^\alpha\bigr\},\\
	\Omega_\alpha
	&= \bigl\{(s,x)\in\mathbb R\times\mathbb R^{n-1}:
	|x|<1,\ -1<s<|x|^{1/\alpha}\bigr\}.
\end{aligned}
\]

The formation and flattening of planar cusps under mappings of finite distortion were studied by Koskela and Takkinen~\cite{KT2007,KT2010a,KT2010b} and Takkinen~\cite{T2007}. Iwaniec, Onninen and Zhu obtained sharp results on cusp singularities for deformations of finite bi-conformal energy in higher dimensions~\cite{IOZ2021a} and for planar $L^p$-quasidisks~\cite{IOZ2021b}. 

For outward cusp domains, we have 

\begin{theorem}\label{thmout}
	Let $n\geq 2$ and $1\le p <\infty$. Let $\Omega^\alpha\subset\mathbb{R}^n$ be an outward cusp domain, and let $B\subset\mathbb{R}^n$ be a ball such that $|B|=|\Omega^\alpha|$. There exists an incompressible homeomorphism $f^\alpha: B\to\Omega^\alpha$ such that $f^\alpha\in W^{1,p}(B;\mathbb{R}^n)$for $1\leq p<p_c=n\frac{\alpha(n-1)+1}{\alpha(n-1)+1-n}.$
	Moreover, for $p \ge n\frac{\alpha(n-1)+1}{\alpha(n-1)+1-n}$, there is no incompressible homeomorphism $f:B\to \Omega^\alpha$, such that $f\in W^{1,p}(B;\mathbb R^n)$.
\end{theorem}

For inward cusp domains, we have

\begin{theorem} \label{thmin}
	Let $n\geq3$ and $1\le p < \infty$. Let $\Omega_\alpha\subset\mathbb{R}^n$ be an inward cusp domain, and let $B\subset\mathbb{R}^n$ be a ball such that $|B|=|\Omega_\alpha|$. There exists an incompressible homeomorphism $f_\alpha: B\to\Omega_\alpha$ such that  $f_\alpha\in W^{1,p}(B,\Omega_\alpha)$ if $\alpha <\frac{(n-2)p^2+(n+1)p-n}{(p-n)((n-2)p-(n-1))}$ and $p>n$, or $p\le n$. 
	Moreover, if $p>n$ and $\alpha\ge\frac{(n-2)p^2+(n+1)p-n}{(p-n)((n-2)p-(n-1))}$, then there is no incompressible homeomorphism $f:B\to \Omega_\alpha$, such that $f\in W^{1,p}(B;\mathbb R^n)$.
\end{theorem}

In the planar case, we can construct an incompressible homeomorphism from a disk \(B\), with \(|B|=|\Omega_\alpha|\), onto \(\Omega_\alpha\), belonging to \(W^{1,\infty}\). See Section 4.1.

In Section~5, we study the von Koch snowflake. It is well known that the von Koch snowflake curve is non-rectifiable. 

\begin{theorem}\label{koch}
	Let $K$ be the standard Koch snowflake domain, $B$ be a disk with $|B|=|K|$. Then there exists an incompressible homeomorphism $F:B\to K$, such that $F\in W^{1,p}$ for $p<\frac{\log9-\log4}{\log4-\log3}$. For $p\ge \frac{\log9-\log4}{\log4-\log3}$, there is no incompressible homeomorphism $F:B\to K$, such that $F\in W^{1,p}(B;\mathbb R^n)$.
\end{theorem}

In Section~6, we study domains whose boundaries have positive measure. 

\begin{theorem}\label{bd}
	For $n\geq 2$ and a ball $B\subset\mathbb{R}^n$, there exist a domain $\Omega\subset\mathbb{R}^n$ with $|\Omega|=|B|$ and $\mathcal{L}^n(\partial\Omega)>0$, and an incompressible homeomorphism $f\colon B\to\Omega$ such that $f\in W^{1,n}(B;\mathbb{R}^n)$. Moreover if $\Omega\subset\mathbb{R}^n$ is any bounded domain satisfying $\mathcal{L}^n(\partial\Omega)>0$ and a homeomorphism $g: B\to\Omega$ belongs to $W^{1,p}(B;\mathbb{R}^n)$, then $p\leq n$.
\end{theorem}

\section{Preliminaries}

We show that there is a measure-preserving and bi-Lipschitz homeomorphism from a ball to a domain with a regular shape.
\begin{lemma}\label{mainlemma}
	Let $C'$ be a star-shaped domain with center at $O$. In the polar coordinate,
	\[
	C'=\{(r,\theta):\theta\in \mathbb S^{n-1},\,0\le r<P(\theta)\}.
	\]
	
	If $P:\mathbb S^{n-1}\to(0,\infty)$ is Lipschitz and $B_R$ is a ball centered at the origin with $|B_R|=|C'|$, then there exists a bi-Lipschitz homeomorphism $f:C'\to B_R$ such that $J_f=1$ almost everywhere.
\end{lemma}

\begin{remark}
	To make this lemma more plausible, we show a construction in $\mathbb{R}^2$.
	Let $C_2=\{(x,y)\in \mathbb{R}^2:|x|<1,|y|<1\},B_2=\{x\in \mathbb{R}^2:|x|<1\}$, and define $f:C_2\to B_2, f(r,\theta)=(\tilde r,\tilde \theta)=(r\cos\theta,\frac{\pi}{4}\tan\theta) $ for $0<\theta<\pi/4$ and define $f$ on other seven parts by symmetry. It is easy to verify that $f$ is bi-Lipschitz and has constant Jacobian.
\end{remark}

To prove Lemma~\ref{mainlemma}, we need the following classical theorem from Dacorogna and Moser \cite{DM}.
\begin{theorem}\label{DM}
	Let $k\ge0$ be an integer, $0<\alpha<1$. Suppose $\Omega$ has a $\mathcal{C}^{k+3,\alpha}$ boundary $\partial\Omega$, where $\mathcal{C}^{k,\alpha}$ denotes the standard Hölder space. Let $f,g\in\mathcal{C}^{k,\alpha}(\overline{\Omega})$ with $f,g>0$ on $\overline{\Omega}$. Then there exists a diffeomorphism $\varphi$ with $\varphi,\varphi^{-1}\in\mathcal{C}^{k+1,\alpha}(\overline{\Omega};\mathbb{R}^n)$ solving
	\[
	\begin{cases}
		g(\varphi(x))\det\nabla\varphi(x)=\lambda f(x),&x\in\Omega,\\
		\varphi(x)=x,&x\in\partial\Omega,
	\end{cases}
	\]
	where $\lambda=\displaystyle\dfrac{\int_\Omega g}{\int_\Omega f}$.
\end{theorem}

\begin{proof}[Proof of Lemma~\ref{mainlemma}]
	Choose $c>0$ such that $cR\le\min_{\mathbb S^{n-1}}P$. Define $g:B_R\to C'$ by $g(0)=0$ and
	\[
	g(r\theta)=\left(cr+\frac{P(\theta)-cR}{R^2}r^2\right)\theta.
	\]
	For each $\theta$, the radial function maps $[0,R]$ onto $[0,P(\theta)]$, and
	\[
	\frac{\partial}{\partial r}\left(cr+\frac{P(\theta)-cR}{R^2}r^2\right)
	=c+\frac{2(P(\theta)-cR)}{R^2}r\ge c>0.
	\]
	Together with the Lipschitz continuity of $P$, this uniform lower bound implies that $g$ is bi-Lipschitz. Its Cartesian Jacobian is
	\[
	J_g(r\theta)
	=\left(c+\frac{2(P(\theta)-cR)}{R^2}r\right)
	\left(c+\frac{P(\theta)-cR}{R^2}r\right)^{n-1}
	\]
	almost everywhere. This expression extends to a positive Lipschitz function on $\overline{B_R}$, with value $c^n$ at the origin. Moreover, the change-of-variables formula gives
	\[
	\int_{B_R}J_g(x)\,dx=|C'|=|B_R|.
	\]
	Fix $0<\beta<1$. By Theorem~\ref{DM} with $k=0$, there exists a diffeomorphism $h:B_R\to B_R$, with $h,h^{-1}\in C^{1,\beta}(\overline{B_R};\mathbb R^n)$, such that $J_h=J_g$. Set $f=h\circ g^{-1}$. Then $f:C'\to B_R$ is bi-Lipschitz, and the chain rule yields
	\[
	J_f(y)=\frac{J_h(g^{-1}(y))}{J_g(g^{-1}(y))}=1
	\]
	for almost every $y\in C'$.
\end{proof}

By Lemma~\ref{mainlemma}, if we want to study measure-preserving mapping from a ball to some domain, we can substitute the ball by a cone or some other regular shapes.

Next we recall some properties of functions in Sobolev spaces. The following statements can be found, for example, in \cite{EG}.

\begin{lemma}
	Let $u$ be a function belonging to the Sobolev class
	$W^{1,p}(\Omega)$ where $\Omega \subseteq \mathbb{R}^n$
	and $p>n$. Then
	\[
	|u(x)-u(y)|
	\leq
	C(p,n)s^{1-\frac{n}{p}}
	\left(
	\int_{B_s} |Du|^p
	\right)^{1/p}
	\]
	for almost every $x,y \in B_s = B(x_0,s) \subseteq \Omega$.
	If $n=1$, then the estimate also holds for $p=n=1$.
	Furthermore, for the continuous representative the estimate 
	holds for every $x,y\in B_s$.
\end{lemma}

\begin{theorem}
	Let $\Omega \subseteq \mathbb{R}^n$ be a domain and let
	$u \in W^{1,p}(\Omega)$. Then $u$ has a representative $\tilde{u}$
	that is absolutely continuous on almost all line segments in $\Omega$
	parallel to the coordinate axes and whose (classical) partial derivatives
	belong to $L^p(\Omega)$.
\end{theorem}

\begin{lemma}
	Let $\Omega\subset\mathbb{R}^{n}$ be open and let
	$u\in W^{1,p}_{\mathrm{loc}}(\Omega;\mathbb{R}^{n})$,
	where $1\leq p\leq\infty$.
	Then $u$ is approximately differentiable at almost every
	$x\in\Omega$, and its approximate differential agrees with
	its weak differential:
	\[
	D_{\mathrm{ap}}u(x)=Du(x)
	\qquad\text{for almost every }x\in\Omega.
	\]
	More precisely, for almost every $x\in\Omega$ and every
	$\varepsilon>0$,
	\[
	\lim_{r\to 0}
	\frac{
		\mathcal{L}^{n}\!\left(
		\left\{
		y\in B(x,r):
		|u(y)-u(x)-Du(x)(y-x)|
		>\varepsilon |y-x|
		\right\}
		\right)
	}{
		\mathcal{L}^{n}(B(x,r))
	}
	=0.
	\]
	Here $\mathcal{L}^{n}$ denotes $n$-dimensional Lebesgue measure.
\end{lemma}
\begin{definition}
	A mapping $f:\Omega\subset\mathbb{R}^n\to\mathbb{R}^n$ satisfies Lusin $(N)$ condition if it maps sets of Lebesgue measure zero to sets of Lebesgue measure zero, i.e. for every $E\subset\Omega$,
	\[
	\mathcal{L}^n(E)=0\quad\Longrightarrow\quad\mathcal{L}^n(f(E))=0.
	\]
\end{definition}
\begin{theorem}
	A mapping $f$ in $W^{1,p}(\Omega, \mathbb{R}^n)$ for $p>n$ satisfies the Lusin $(N)$ condition.
\end{theorem}

See, for example, \cite{HK}. We also recall the result in Federer\cite{F}, which provides a sufficient condition for formula of change of variable.

\begin{theorem}\label{federer}
	Suppose that $\Phi \colon \Omega \to \mathbb R^n$ is a homeomorphism defined on an open set $\Omega \subset \mathbb R^n$ that has the Lusin $\mathcal{N}$‑condition and is approximately differentiable almost everywhere. Then the change of variables formula (\ref{eq:change_var_1.1}) holds true,
	
	\begin{equation}\label{eq:change_var_1.1}
		\int_{\Omega} g(\Phi(x)) |J_{\Phi}(x)| \,dx = \int_{\Phi(\Omega)} g(y) \,dy.
	\end{equation}
	
	Here $J_\Phi(x) = \det \operatorname{ap} D\Phi(x)$. In particular, if $J_\Phi(x)=1$ almost everywhere, then $\Phi$ is measure-preserving.
\end{theorem}

Throughout the paper, we write $A\lesssim B$ if $A\leq CB$ for some positive constant $C>0$, and $A\sim B$ if $A\lesssim B$ and $B\lesssim A$. The implicit constants are independent of the relevant variables unless otherwise stated. 

\section{Outward Cusp Domain}

First we define two domains in $\mathbb{R}^n$:
\begin{align*}
	C &= \bigl\{(s,x)\in \mathbb{R} \times \mathbb{R}^{n-1}:\,0<s<1,\;|x|<s\bigr\},\\
	\Omega^\alpha &= \bigl\{(s,x)\in \mathbb{R} \times \mathbb{R}^{n-1}:\,0<s<t_\alpha,\;|x|<s^\alpha\bigr\},
\end{align*}
where $\alpha>1$, and $t_\alpha$ is chosen so that $\mathcal{L}^n(C)=\mathcal{L}^n(\Omega^\alpha)$.

\begin{proof}[Proof of Theorem~\ref{thmout}]
	By Lemma 2.1, since $|B|=|C|$ and $C$ is a bounded Lipschitz star-shaped domain, there exists a measure-preserving bi-Lipschitz homeomorphism
	\[
	h:C\longrightarrow B.
	\]
	Consequently, if $u:B\to\Omega^\alpha$ is an incompressible
	$W^{1,p}$ homeomorphism, then
	\[
	u\circ h:C\longrightarrow\Omega^\alpha
	\]
	is also an incompressible $W^{1,p}$ homeomorphism. Conversely, a mapping defined on $C$ can be transferred to $B$ in the same way. Thus, the existence and non-existence questions are
	equivalent for the ball and the cone.

	\noindent \textit{Proof of the first part.} Define $f\colon (s,x)\mapsto (\tilde{s},\tilde{x})$ by
	\[
	\begin{cases}
		\tilde{s}= \left(\dfrac{\alpha(n-1)+1}{n}\right)^{\frac{1}{\alpha(n-1)+1}} s^{\frac{n}{\alpha(n-1)+1}},\\[4pt]
		\tilde{x}= \dfrac{\tilde{s}^\alpha}{s}x.
	\end{cases}
	\]

	We obtain
	\[
	\frac{\partial\widetilde s}{\partial s}
	=
	\frac{n}{\alpha(n-1)+1}
	\left(\frac{\alpha(n-1)+1}{n}\right)^{
		\frac{1}{\alpha(n-1)+1}}
	s^{\frac{n}{\alpha(n-1)+1}-1},
	\]
	
	\[
	\frac{\partial\widetilde s}{\partial x}=0
	\]

	\[
	\frac{\partial\widetilde x}{\partial x}
	=
	\left(\frac{\alpha(n-1)+1}{n}\right)^{
		\frac{\alpha}{\alpha(n-1)+1}}
	s^{\frac{\alpha n}{\alpha(n-1)+1}-1}I_{n-1},
	\]
	and
	\[
	\frac{\partial\widetilde x}{\partial s}
	=
	\left(\frac{\alpha n}{\alpha(n-1)+1}-1\right)
	\left(\frac{\alpha(n-1)+1}{n}\right)^{
		\frac{\alpha}{\alpha(n-1)+1}}
	s^{\frac{\alpha n}{\alpha(n-1)+1}-2}x.
	\]
	
	\[
	\begin{aligned}
		J_f
		&=\det Df\\
		&=
		\frac{n}{\alpha(n-1)+1}
		\left(\frac{\alpha(n-1)+1}{n}\right)^{
			\frac{1+\alpha(n-1)}{\alpha(n-1)+1}}\\
		&\qquad\cdot
		s^{\frac{n}{\alpha(n-1)+1}-1
			+(n-1)\left(\frac{\alpha n}{\alpha(n-1)+1}-1\right)}
		=1.
	\end{aligned}
	\]
	
	Moreover, since $|x|<s$, we have
	\[
	\begin{aligned}
		|Df(s,x)|
		&\lesssim
		s^{\frac{n}{\alpha(n-1)+1}-1}
		+s^{\frac{\alpha n}{\alpha(n-1)+1}-2}|x|
		+s^{\frac{\alpha n}{\alpha(n-1)+1}-1}\\
		&\lesssim s^{\frac{n}{\alpha(n-1)+1}-1}.
	\end{aligned}
	\]
	Here we have used $\alpha>1$ and $0<s<1$.
	
	Consequently,
	\[
	\begin{aligned}
		\int_C |Df|^p\,dx\,ds
		&\lesssim
		\int_0^1
		s^{p\left(\frac{n}{\alpha(n-1)+1}-1\right)}
		s^{n-1}\,ds\\
		&=
		\int_0^1
		s^{n-1-\frac{p(\alpha(n-1)+1-n)}
			{\alpha(n-1)+1}}\,ds.
	\end{aligned}
	\]
	The integral is finite if and only if
	\[
	p<
	\frac{n[\alpha(n-1)+1]}
	{\alpha(n-1)+1-n}=p_c.
	\]
	Thus $f\in W^{1,p}(C;\mathbb R^n)$ for every
	$1\leq p<p_c$, completing the proof of the first part.

	\noindent \textit{Proof of the second part.}
	Suppose $f\in W^{1,p}(C)$ with $p\ge p_c$. Note that $p_c>n$, so $f$ is H\"{o}lder continuous, and $f$ is differentiable almost everywhere and satisfies the Lusin $\mathcal{N}$‑condition, hence it is measure‑preserving by Theorem \ref{federer}. We may assume $f$ sends the tip of the cone $C$ to the tip of the cusp domain $\Omega^\alpha$. Because by Lemma 2.1, there exists a measure-preserving bi-Lipschitz homeomorphism $h:C\to B$. Since $p>n$, $f$ extends continuously to $\overline C$,
	and there exists $a\in\partial C$ such that
	$\overline f(a)=0$. Let $0$ be the tip of $C$.
	Since $\overline h(0)\in\partial B$, we can choose a rotation $R:B\to B$ such that $R(\overline h(0))=\overline h(a)$.
	Replacing $f$ by $f\circ h^{-1}\circ R\circ h:C\to\Omega^\alpha$, we have a mapping that sends the tip of $C$ to the tip of $\Omega^\alpha$ .

	Define $C_r=\{(s,x)\in C: s<r\}$ for $r<1$, then 
	
	\begin{equation} \label{ineq1}
		\mathcal{L}^n(C_r)\sim r^n
	\end{equation}

	Use the notation
	\[
	\Omega_R^\alpha = B(0,R)\cap\Omega^\alpha,\quad R<t_\alpha,
	\]
	then 
	\begin{equation}\label{ineq2}
		\mathcal{L}^n(\Omega_R^\alpha)\sim R^{\alpha(n-1)+1}
	\end{equation}
	
	By Morrey's inequality, for $x,y\in C_r$,
	\[
	|f(x)-f(y)|\leq C(n,p)|x-y|^{1-\frac{n}{p}}\left(\int_{C_r}|Df|^p\right)^{\frac1p},
	\]
	where $C(n,p)$ is the constant of Morrey's inequality. So we have $\diam{f(C_r)}<C(n,p)r^{1-\frac{n}{p}}\left(\int_{C_r}|Df|^p\right)^{\frac1p},$
	and $f(C_r)\subset \Omega_{R_1}^\alpha$ with
	\begin{equation}\label{ineq3}
		R_1=C(n,p) r^{1-\frac{n}{p}}\left(\int_{C_r}|Df|^p\right)^{\frac1p}.
	\end{equation}

	Because we have already known that $f$ is measure-preserving, we have
	
	\begin{equation}\label{ineq4}
		\mathcal{L}^n(C_r) = \mathcal{L}^n(f(C_r))\leq \mathcal{L}^n(\Omega_{R_1}^\alpha) 
	\end{equation}
	
	Combining (\ref{ineq1}), (\ref{ineq2}), (\ref{ineq3}), (\ref{ineq4}), we have
	\[
	r^n \lesssim \mathcal{L}^n(C_r)\lesssim \mathcal{L}^n(\Omega_R^\alpha) \lesssim r^{\left(1-\frac{n}{p}\right)\bigl(\alpha(n-1)+1\bigr)}\left(\int_{C_r}|Df|^p\right)^{\frac1p\bigl(\alpha(n-1)+1\bigr)}.
	\]
	Letting $r\to0$, we deduce $p<p_c$, which is a contradiction.
	
\end{proof}

\section{Inward Cusp Domain}
\subsection{Dimension 2}
	Let $\mathbb{D} \subset \mathbb{R}^2$ be the open unit disk. Define the inward cusp domain
	\[
	\Omega = \{(r,\theta) : 0 < r < 1,\ -\bar{\alpha}(r) < \theta < \bar{\alpha}(r)\}
	\]
	with $\pi>\bar{\alpha}(r) > \frac{3\pi}{4}$ for all $r\in(0,1)$, $\bar\alpha(r)$ tends to $\pi$ as $r$ tends to 0, and $\bar{\alpha}$ is Lipschitz. The target sector
	\[
	S = \left\{(r,\theta) : 0 < r < 1,\ -\frac{3\pi}{4} < \theta < \frac{3\pi}{4}\right\}.
	\]
\begin{theorem}
	There is a bi-$W^{1,\infty}$ homeomorphism with constant Jacobian from $\Omega$ to $\mathbb{D}$.
\end{theorem}
\begin{proof}
	We construct a radially preserving bi-$W^{1,\infty}$ homeomorphism  $\Phi: \Omega \to S$ by linear angular scaling:
	\[
	\Phi(r, \theta) = \bigl(r,\ \frac{3\pi/4}{\bar{\alpha}(r)}\theta \bigr)
	\]
	
	After some calculation, we have $J_\Phi=\frac{3\pi/4}{\bar{\alpha}(r)}$, which is Lipschitz and non-zero on the closure of $\Omega$.
	And by the construction in the proof of Lemma~\ref{mainlemma}, we can find a bi-$W^{1,\infty}$ homeomorphism $\Psi:\Omega\rightarrow\mathbb{D}$ such that $J_\Psi$ is Lipschitz and non-zero. Again by Theorem \ref{DM}, we can find a bi-Lipschitz homeomorphism $g:\mathbb{D}\rightarrow \mathbb{D}$, such that $J_g(x)=\frac{|\mathbb{D}|}{|\Omega|}J_{\Psi^{-1}}(x)$, so $g\circ \Psi$ is the desired homeomorphism.
\end{proof}

\subsection{Dimensions higher than 2}
	\begin{example}
	Use cylindrical coordinates here and let
	\[
	\Omega_\alpha
	=
	\{(x,r,\theta):0\leq r<1,\ -1<x<r^{1/\alpha}\},
	\]
	where $\theta\in\mathbb{S}^{n-2}$ and $\alpha\geq1$.
	
	Define $F_\alpha:\Omega_1\rightarrow\Omega_\alpha$ by
	\[
	(\tilde x,\tilde r,\tilde\theta)
	=
	\begin{cases}
		\left(
		xr^{\frac{(n-1)(1-\alpha)}{(n-1)\alpha+1}},
		r^{\frac{n\alpha}{(n-1)\alpha+1}},
		\theta
		\right),
		& r>|x|,\\[3mm]
		\left(
		-|x|^{\frac{n}{(n-1)\alpha+1}},
		|x|^{\frac{n\alpha}{(n-1)\alpha+1}-1}r,
		\theta
		\right),
		& r\leq|x|.
	\end{cases}
	\]
	For \(r\leq |x|\), this is precisely the construction used in Theorem 1.1.
	
	The Jacobian in the Euclidean metric is
	\[
	J_{F_\alpha}
	=
	\left(\frac{\tilde r}{r}\right)^{n-2}
	\det\frac{\partial(\tilde x,\tilde r)}{\partial(x,r)}.
	\]
	For $r>|x|$, this gives
	\begin{align*}
	J_{F_\alpha}
	&=
	\left(
	r^{\frac{n\alpha}{(n-1)\alpha+1}-1}
	\right)^{n-2}
	r^{\frac{n}{(n-1)\alpha+1}-1}
	\frac{n\alpha}{(n-1)\alpha+1}
	r^{\frac{n\alpha}{(n-1)\alpha+1}-1}
	\\
	&=
	\frac{n\alpha}{(n-1)\alpha+1}.
\end{align*}
For $r\leq|x|$, similarly
\begin{align*}
	J_{F_\alpha}
	&=
	\left(
	|x|^{\frac{n\alpha}{(n-1)\alpha+1}-1}
	\right)^{n-2}
	\frac{n}{(n-1)\alpha+1}
	|x|^{\frac{n}{(n-1)\alpha+1}-1}
	|x|^{\frac{n\alpha}{(n-1)\alpha+1}-1}
	\\
	&=
	\frac{n}{(n-1)\alpha+1}.
\end{align*}
	Therefore, $J_{F_\alpha}$ is constant on each region, but these
	constants differ. We can fix this problem by defining another mapping:
	
	Let
	\[
	E_\alpha=\{(x,r,\theta):0\le r<1,\ -1<x<(2\alpha-1)r\}.
	\]
	\[
	P_\alpha:E_\alpha\longrightarrow\Omega_1,
	\quad
	P_\alpha(x,r,\theta)=
	\begin{cases}
		(x,r,\theta),&x\le-r,\\[1mm]
		\left(\dfrac{x+r}{\alpha}-r,\ r,\theta\right),&x>-r.
	\end{cases}
	\]
	so \[
	J_{P_\alpha}=
	\begin{cases}
		1,&x\leq-r,\\
		1/\alpha,&x>-r.
	\end{cases}
	\]
	
	\[
		G_\alpha:=F_\alpha\circ P_\alpha:E_\alpha\longrightarrow\Omega_\alpha,
		\quad
		J_{G_\alpha}=const.
	\]
	
	As $P_\alpha$ is bi-Lipschitz, we will omit it in the later steps. We have
	\[
	|DF_\alpha|
	\lesssim
	\begin{cases}
		r^{\frac{n}{(n-1)\alpha+1}-1},
		& r>|x|,\\[2mm]
		|x|^{\frac{n}{(n-1)\alpha+1}-1},
		& r\leq|x|.
	\end{cases}
	\]
	\begin{align*}
		\int_{\Omega_1}|DF_\alpha|^p
		&\lesssim
		\int_0^1\int_{-r}^{r}
		r^{p(\frac{n}{(n-1)\alpha+1}-1)}
		r^{n-2}\,dx\,dr
		\\
		&\quad+
		\int_{-1}^0\int_0^{|x|}
		|x|^{p(\frac{n}{(n-1)\alpha+1}-1)}
		r^{n-2}\,dr\,dx
		\\
		&\lesssim
		\int_0^1
		r^{n-1+p(\frac{n}{(n-1)\alpha+1}-1)}
		\,dr.
	\end{align*}
	This integral converges when
	\[
	n+p\left(\frac{n}{(n-1)\alpha+1}-1\right)>0.
	\]
	Thus, for $\alpha>1$,
	\[
	F_\alpha\in W^{1,p}(\Omega_1;\mathbb{R}^n)
	\quad \text{provided }
	1\le p<
	n\frac{\alpha(n-1)+1}{\alpha(n-1)+1-n},
	\]
	\[
	\text{i.e. }\alpha< \frac{p-pn-n}{(n-p)(n-1)} \quad \text{for } p>n,\quad \text{or} \quad 1\le p \le n.
	\]
\end{example}

\begin{remark}
	This example shows that we can extend the mapping constructed in Theorem~\ref{thmout} and preserve the Sobolev regularity.
\end{remark}

\begin{theorem} \label{incusp}
	Let $n\geq3$, $n<p<\infty$, and $B\subset\mathbb{R}^n$ be a ball such that $|B|=|\Omega_\alpha|$. If
	\[
	\alpha\geq
	\frac{(n-2)p^2+(n+1)p-n}
	{(p-n)((n-2)p-(n-1))},
	\]
	then there is no measure-preserving homeomorphism from the ball $B\subset\mathbb{R}^n$ onto $\Omega_\alpha$ in $W^{1,p}(B,\mathbb{R}^n)$.
\end{theorem}

\begin{proof}
	
	Assume such $F$ exists. Since \(p>n\), Morrey’s inequality implies that \(F\) is Hölder continuous. Consequently, \(F\) admits a continuous extension to \(\overline{B}\) and satisfies
	\[
	|F(x)-F(y)|
	\leq C(n,p)|x-y|^{1-\frac np}, \quad \text{for all } x,y\in\overline{B}.
	\]
	
	Assume for some $a\in\partial B$, $F(a)=o$, where $o$ is the tip of the inwards cusp.
	
	Let
	\[
	S_t=B(a,t)\cap\partial B.
	\]
	where $B(a,t)$ is the n-dimensional ball centered at $a$, then $F(\partial B) \subset \partial \Omega_\alpha$. By Morrey's inequality,
	\[
	F(S_t)\subset U_t
	=
	\left\{
	(x,r,\theta):
	0\leq x\leq C(n,p)t^{1-\frac np}, r=x^\alpha, \theta \in \mathbb{S}^{n-2}
	\right\}.
	\]
	
	Let
	\[
	C_t
	=
	\{
	(x,r,\theta):
	-2C(n,p)t^{1-\frac np}<x<2C(n,p)t^{1-\frac np},
	r<\left(2C(n,p)t^{1-\frac np}\right)^\alpha
	\}\cap \Omega_\alpha,
	\]
	where $C(n,p)$ is the constant of Morrey's inequality.
	
	Choose a smooth cut-off function $u_t$ such that
	\[
	0\leq u_t\leq1,
	u_t=1\text{ on }U_t,
	supp(u_t)\subset C_t.
	\]
	and
	\[
	|\nabla u_t|
	\lesssim t^{-\alpha(1-\frac np)}.
	\]

	Now consider the trace of $u_t\circ F\in W^{1,1}(B)$.
	Throughout the argument, all implicit constants are independent of $t$.
	Recall that $n<p<\infty$ and $\alpha\geq1$.
	
	Since $u_t\circ F=1$ on $S_t$ in the trace sense and $\mathcal H^{n-1}(S_t)\gtrsim t^{n-1}$, the trace inequality on the smooth domain $B$ gives
	\begin{align} \label{ineq41}
		t^{n-1}
		\lesssim
		\int_{S_t}|u_t\circ F|\,d\mathcal H^{n-1}
		\leq
		\int_{\partial B}|u_t\circ F|\,d\mathcal H^{n-1}
		\lesssim
		\int_{B}|u_t\circ F|\,dx
		+
		\int_{B}|\nabla(u_t\circ F)|\,dx.
	\end{align}
	Here the boundary integrals are understood as integrals of the trace of $u_t\circ F$.
	
	By construction, $0\leq u_t\leq1$ and $u_t$ vanishes outside $C_t$ in the target domain. Hence $u_t\circ F$ vanishes outside $F^{-1}(C_t)$, and therefore
	\begin{align} \label{ineq42}
	\int_{B}|u_t\circ F|\,dx
	\leq |F^{-1}(C_t)|.
	\end{align}
	Moreover, 
	\[
	\|\nabla(u_t)\|
	\lesssim t^{-\alpha(1-\frac np)}
	\]
	and the Sobolev chain rule implies
	\[
	|\nabla(u_t\circ F)|
	\lesssim
	t^{-\alpha(1-\frac np)}|DF|
	\quad\text{a.e. in }B.
	\]
	
	Consequently,
	\begin{align} \label{ineq43}
	\int_{B}|\nabla(u_t\circ F)|\,dx
	\lesssim
	t^{-\alpha(1-\frac np)}
	\int_{F^{-1}(C_t)}|DF|\,dx.
	\end{align}
	Combining the estimates (\ref{ineq41}), (\ref{ineq42}) and (\ref{ineq43}), we obtain
	\[
	t^{n-1}
	\lesssim
	|F^{-1}(C_t)|
	+
	t^{-\alpha(1-\frac np)}
	\int_{F^{-1}(C_t)}|DF|\,dx.
	\]
	
	Next, H\"older's inequality yields
	\[
	\int_{F^{-1}(C_t)}|DF|\,dx
	\leq
	|F^{-1}(C_t)|^{1-\frac1p}
	\left(
	\int_{F^{-1}(C_t)}|DF|^p\,dx
	\right)^{1/p}.
	\]
	As $F$ is measure-preserving,
	\[
	|F^{-1}(C_t)|
	\lesssim
	t^{(1-\frac np)(1+\alpha(n-1))},
	\]
	we conclude that
	\begin{align*}
		t^{n-1}
		&\lesssim
		|F^{-1}(C_t)|+
		t^{-\alpha(1-\frac np)}
		|F^{-1}(C_t)|^{1-\frac1p}
		\left(
		\int_{F^{-1}(C_t)}|DF|^p\,dx
		\right)^{1/p}
		\\
		&\lesssim
		t^{(1-\frac np)(1+\alpha(n-1))}+
		t^{(1-\frac np)
			((1+\alpha(n-1))(1-\frac1p)-\alpha)}
		\left(
		\int_{F^{-1}(C_t)}|DF|^p\,dx
		\right)^{1/p}\\
		&\lesssim
		\left[
		t^{(1-\frac np)
			(\frac{1+\alpha(n-1)}p+\alpha)}
		+
		\left(
		\int_{F^{-1}(C_t)}|DF|^p\,dx
		\right)^{1/p}
		\right]\cdot
		t^{(1-\frac np)
			((1+\alpha(n-1))(1-\frac1p)-\alpha)}
		\\
		&=G(t)\,
		t^{(1-\frac np)
			((1+\alpha(n-1))(1-\frac1p)-\alpha)}
	\end{align*}

		Since $G(t)\to0$ as $t \to 0$, we must have
		
		\[
		n-1>(1-\frac np)((1+\alpha(n-1))(1-\frac1p)-\alpha).
		\]
		This inequality is equivalent to
		
		\[
		\alpha <
		\frac{(n-2)p^2+(n+1)p-n}
		{(p-n)((n-2)p-(n-1))}.
		\]

	\end{proof}

	The next example shows that the range asserted in Theorem~\ref{incusp} is sharp, thus completing the proof of Theorem~\ref{thmin}. The construction is from ChatGPT, and we have verified it, simplified it and added more details.

	\begin{example}
		Let $n\ge3$, $p>n$, and $\alpha>1$. Choose
		\begin{equation}\label{eq:gamma}
			\gamma=1+\frac{(n-2)p-(n-1)}{(n-1)(p-1)}(\alpha-1),
		\end{equation}
		and let
		\begin{equation}\label{eq:constants}
			\lambda=\frac{n}{1+(n-1)\gamma},
			\quad
			\delta=(n-1)(\alpha-\gamma),
			\quad
			c=\frac1\lambda\left(2-\frac1{1+(n-1)\alpha}\right).
		\end{equation}
		As $\frac{(n-2)p-(n-1)}{(n-1)(p-1)}<1$, then $1<\gamma<\alpha$ and $0<\lambda<1$. As $0<\lambda<1$, $1+(n-1)\alpha>1$, we have $c>1$.
		
		In cylindrical coordinates, consider
		\[
		C=\{(x,r,\theta):0<x<1,\ 0\le r<1\},
		\quad
		\Omega_\alpha=\{(\tilde x,\tilde r,\theta):-1<\tilde x<\tilde r^{1/\alpha},\ 0\le\tilde r<1\},
		\]
		where $\theta\in\mathbb S^{n-2}$, with the usual identification of angular coordinates on the axis. Let
		\[
		F(x,r,\theta)=(\tilde x,\tilde r,\theta)
		\]
		be given by the following formulae. See Figure~\ref{fig:four-regions} for the partition of the source domain.
	
	\subsection*{Case I}
	For $0<x\le r(1-r^{\lambda\delta})/((n-1)c)$, take
	\begin{equation}\label{eq:I}
		\begin{cases}
			\tilde x=r^\lambda,\\
			\tilde r=\left(r^{(n-1)\lambda\alpha}+(n-1)c\,x\,r^{(n-1)\lambda\gamma-1}\right)^{1/(n-1)}.
		\end{cases}
	\end{equation}
	
	\subsection*{Case II}
	For $r(1-r^{\lambda\delta})/((n-1)c)\le x\le r$, take
	\begin{equation}\label{eq:II}
		\begin{cases}
			\displaystyle\tilde x=r^\lambda+\frac{r^\lambda-r^{\lambda(1+\delta)}}{(n-1)\gamma}-\frac c\gamma x r^{\lambda-1},\\
			\tilde r=r^{\lambda\gamma}.
		\end{cases}
	\end{equation}
	
	\subsection*{Case III}
	For
	\[
	x\left[\frac{(n-1)\alpha+(1+\delta)x^{\lambda\delta}}{c(1+(n-1)\alpha)}\right]^{1/(n-1)}
	\le r\le x,
	\]
	take
	\begin{equation}\label{eq:III}
		\begin{cases}
			\displaystyle\tilde x=x^\lambda\left[1+\frac{1-x^{\lambda\delta}-nc+c(r/x)^{n-1}}{(n-1)\gamma}\right],\\
			\tilde r=x^{\lambda\gamma}.
		\end{cases}
	\end{equation}
	
	\subsection*{Case IV}
	Finally, for
	\[
	0\le r\le x\left[\frac{(n-1)\alpha+(1+\delta)x^{\lambda\delta}}{c(1+(n-1)\alpha)}\right]^{1/(n-1)},
	\]
	take
	\begin{equation}\label{eq:IV}
		\begin{cases}
			\displaystyle\tilde x=-\frac{(n-1)\alpha x^\lambda+x^{\lambda(1+\delta)}}{1+(n-1)\alpha},\\[1ex]
			\displaystyle\tilde r=r x^{\lambda\gamma-1}\left[\frac{c(1+(n-1)\alpha)}{(n-1)\alpha+(1+\delta)x^{\lambda\delta}}\right]^{1/(n-1)}.
		\end{cases}
	\end{equation}
	
	As $\lambda\delta>0$, $c>1$, we have
	\begin{equation}\label{1}
	0\le\frac{1-t^{\lambda\delta}}{(n-1)c}<1.
	\end{equation}
		As \(\delta=(n-1)(\alpha-\gamma)\ge0\), when \(0<x<1\), \(x^{\lambda\delta}\le1\). By \(\gamma\ge1\),\(0<\lambda\le1\) and $c=\frac1\lambda\left(2-\frac1{1+(n-1)\alpha}\right)$, we have
	\begin{equation}
	\begin{aligned}
		0&<(n-1)\alpha+(1+\delta)x^{\lambda\delta}\\
		&\le(n-1)\alpha+1+\delta\\
		&=1+2(n-1)\alpha-(n-1)\gamma\\
		&<1+2(n-1)\alpha\\
		&\le\frac{1+2(n-1)\alpha}{\lambda}\\
		&=c\bigl(1+(n-1)\alpha\bigr).
	\end{aligned}
	\end{equation}
	
	So 
	\begin{equation}\label{2}
		0<\frac{(n-1)\alpha+(1+\delta)x^{\lambda\delta}}{c\bigl(1+(n-1)\alpha\bigr)}<1.
	\end{equation}
	
	\eqref{1}, \eqref{2} ensure that these regions partition $C$. The formulae agree on the interfaces by \eqref{eq:constants}. See Figure~\ref{fig:four-regions}.
	
	\begin{figure}[htbp]
		\centering
		\begin{tikzpicture}[x=5.8cm,y=5.8cm,font=\small]
			\pgfmathsetmacro{\partN}{3}
			\pgfmathsetmacro{\partP}{4}
			\pgfmathsetmacro{\partAlpha}{3}
			\pgfmathsetmacro{\partGamma}{1+((\partN-2)*\partP-(\partN-1))/((\partN-1)*(\partP-1))*(\partAlpha-1)}
			\pgfmathsetmacro{\partLambda}{\partN/(1+(\partN-1)*\partGamma)}
			\pgfmathsetmacro{\partDelta}{(\partN-1)*(\partAlpha-\partGamma)}
			\pgfmathsetmacro{\partC}{(2-1/(1+(\partN-1)*\partAlpha))/\partLambda}
			
			\fill[blue!12] (0,0)--(1,1)--(0,1)--cycle;
			\fill[orange!18] (0,0)--(1,0)--(1,1)--cycle;
			\fill[red!20] (0,0)--plot[domain=0:1,samples=100,variable=\t] ({\t*(1-pow(\t,\partLambda*\partDelta))/((\partN-1)*\partC)},\t)--cycle;
			\fill[green!17] (0,0)--(1,0)--plot[domain=1:0,samples=100,variable=\t] (\t,{\t*pow(((\partN-1)*\partAlpha+(1+\partDelta)*pow(\t,\partLambda*\partDelta))/(\partC*(1+(\partN-1)*\partAlpha)),1/(\partN-1))})--cycle;
			
			\draw[thick] plot[domain=0:1,samples=100,variable=\t] ({\t*(1-pow(\t,\partLambda*\partDelta))/((\partN-1)*\partC)},\t);
			\draw[thick] (0,0)--(1,1);
			\draw[thick] plot[domain=0:1,samples=100,variable=\t] (\t,{\t*pow(((\partN-1)*\partAlpha+(1+\partDelta)*pow(\t,\partLambda*\partDelta))/(\partC*(1+(\partN-1)*\partAlpha)),1/(\partN-1))});
			
			\draw[gray!75,dashed] (0,1)--(1,1)--(1,0);
			\draw[->] (0,0)--(1.08,0) node[right] {$x$};
			\draw[->] (0,0)--(0,1.08) node[above] {$r$};
			\node[below left] at (0,0) {$0$};
			\node[below] at (1,0) {$1$};
			\node[left] at (0,1) {$1$};
			
			\node[red!75!black] (partI) at (-0.16,0.52) {$\mathrm{I}$};
			\draw[red!75!black] (partI.east)--(0.032,0.52);
			\node[blue!75!black] at (0.34,0.73) {$\mathrm{II}$};
			\node[orange!85!black] at (0.77,0.66) {$\mathrm{III}$};
			\node[green!45!black] at (0.65,0.25) {$\mathrm{IV}$};
			\node[rotate=45,above] at (0.85,0.85) {$r=x$};
		\end{tikzpicture}
		\caption{The four regions in the $(x,r)$-section of $C$, illustrated for $n=3$, $p=4$, and $\alpha=3$.}
		\label{fig:four-regions}
	\end{figure}
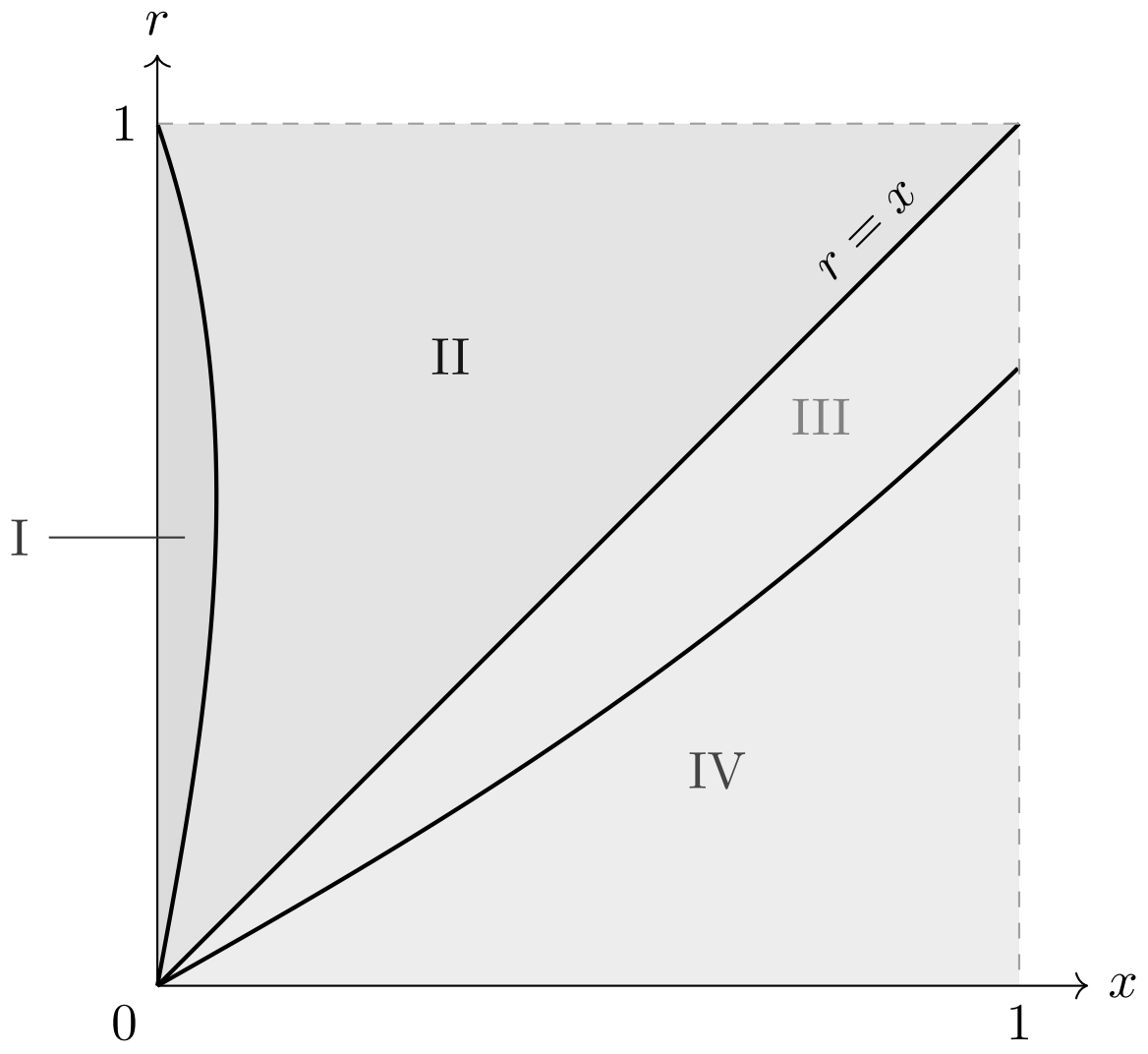
	
	By the definition of the function, we only need to verify that the map $(x,r)\mapsto(\tilde{x},\tilde{r})$ is a bijection. For each $0<t<1$, the nested rectangles $\max\{x,r\}=t$ is mapped monotonically onto the portions of the left, upper, and right sides of
	\[
	\left[-\frac{(n-1)\alpha t^\lambda+t^{\lambda(1+\delta)}}{1+(n-1)\alpha},\ t^\lambda\right]\times[0,t^{\lambda\gamma}]
	\]
	that belong to the target domain. See Figure~\ref{fig:meridian-map}. The left endpoint decreases strictly with $t$, while the right endpoint and the height increase strictly. These arcs therefore partition the target domain: each target point lies on the rectangle at its unique first entry time. Thus $F$ is a continuous bijection, including on the axis, and hence a homeomorphism by invariance of domain. This also explains the idea behind the construction: we first match corresponding boundary arcs of nested rectangles and then impose these restrictions: boundary conditions, continuity across the interfaces, and the constant-Jacobian requirement.
	
	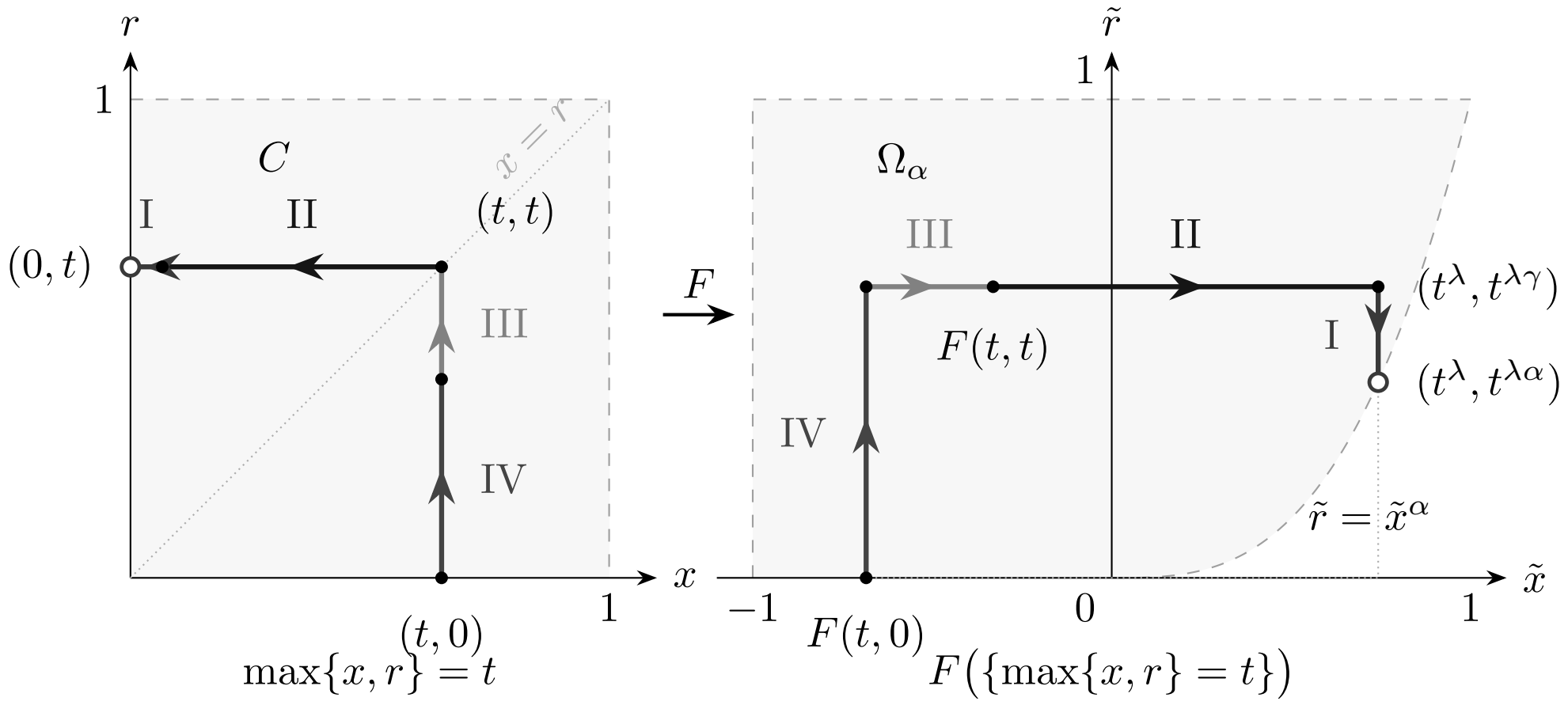
\begin{figure}[htbp]
		\centering
		\begin{tikzpicture}[
			font=\small,
			>=Stealth,
			flow/.style={
				line width=1.2pt,
				postaction={decorate},
				decoration={
					markings,
					mark=at position 0.55 with {\arrow{Stealth}}
				}
			},
			caseI/.style={red!75!black},
			caseII/.style={blue!75!black},
			caseIII/.style={orange!85!black},
			caseIV/.style={green!45!black},
			guide/.style={gray!65,densely dotted},
			boundary/.style={gray!75,dashed}
			]
			
			\pgfmathsetmacro{\figN}{3}
			\pgfmathsetmacro{\figP}{4}
			\pgfmathsetmacro{\figAlpha}{3}
			\pgfmathsetmacro{\figT}{0.65}
			
			\pgfmathsetmacro{\figGamma}{1+((\figN-2)*\figP-(\figN-1))/((\figN-1)*(\figP-1))*(\figAlpha-1)}
			\pgfmathsetmacro{\figLambda}{\figN/(1+(\figN-1)*\figGamma)}
			\pgfmathsetmacro{\figDelta}{(\figN-1)*(\figAlpha-\figGamma)}
			\pgfmathsetmacro{\figC}{(2-1/(1+(\figN-1)*\figAlpha))/\figLambda}
			\pgfmathsetmacro{\figU}{pow(\figT,\figLambda*\figDelta)}
			
			\pgfmathsetmacro{\figA}{\figT*(1-\figU)/((\figN-1)*\figC)}
			\pgfmathsetmacro{\figB}{\figT*pow(((\figN-1)*\figAlpha+(1+\figDelta)*\figU)/(\figC*(1+(\figN-1)*\figAlpha)),1/(\figN-1))}
			
			\pgfmathsetmacro{\figR}{pow(\figT,\figLambda)}
			\pgfmathsetmacro{\figH}{pow(\figT,\figLambda*\figGamma)}
			\pgfmathsetmacro{\figS}{pow(\figT,\figLambda*\figAlpha)}
			\pgfmathsetmacro{\figL}{-\figR*((\figN-1)*\figAlpha+\figU)/(1+(\figN-1)*\figAlpha)}
			\pgfmathsetmacro{\figM}{\figR*(1+(1-\figU-(\figN-1)*\figC)/((\figN-1)*\figGamma))}
			
			\begin{scope}[x=4cm,y=4cm]
				\fill[black!3] (0,0) rectangle (1,1);
				
				\draw[boundary] (0,1)--(1,1)--(1,0);
				\draw[->] (0,0)--(1.10,0) node[right] {$x$};
				\draw[->] (0,0)--(0,1.10) node[above] {$r$};
				
				\node[below] at (1,0) {$1$};
				\node[left] at (0,1) {$1$};
				\node at (0.30,0.88) {$C$};
				
				\draw[guide] (0,0)--(1,1) node[pos=0.88,above,sloped] {$x=r$};
				
				\coordinate (S0) at (\figT,0);
				\coordinate (S1) at (\figT,\figB);
				\coordinate (S2) at (\figT,\figT);
				\coordinate (S3) at (\figA,\figT);
				\coordinate (S4) at (0,\figT);
				
				\draw[flow,caseIV] (S0)--node[midway,right=5pt] {$\mathrm{IV}$}(S1);
				\draw[flow,caseIII] (S1)--node[midway,right=5pt] {$\mathrm{III}$}(S2);
				\draw[flow,caseII] (S2)--node[midway,above=5pt] {$\mathrm{II}$}(S3);
				\draw[flow,caseI] (S3)--node[midway,above=5pt] {$\mathrm{I}$}(S4);
				
				\foreach \pt in {S0,S1,S2,S3}
				\fill (\pt) circle[radius=1.5pt];
				
				\draw[caseI,fill=white,line width=0.9pt] (S4) circle[radius=2.1pt];
				
				\node[below=5pt] at (S0) {$(t,0)$};
				\node[above right=4pt] at (S2) {$(t,t)$};
				\node[left=5pt] at (S4) {$(0,t)$};
				
				\node at (0.50,-0.20) {$\max\{x,r\}=t$};
			\end{scope}
			
			\draw[->,thick] (4.45,2.2)--node[above] {$F$}(5.05,2.2);
			
			\begin{scope}[xshift=8.2cm,x=3cm,y=4cm]
				\fill[black!3] (-1,0)--(-1,1)--(1,1)--plot[domain=1:0,samples=80] (\x,{pow(\x,\figAlpha)})--cycle;
				
				\draw[boundary] (-1,0)--(-1,1)--(1,1);
				\draw[boundary] plot[domain=0:1,samples=80] (\x,{pow(\x,\figAlpha)});
				
				\draw[->] (-1.10,0)--(1.10,0) node[right] {$\tilde x$};
				\draw[->] (0,0)--(0,1.10) node[above] {$\tilde r$};
				
				\node[below] at (-1,0) {$-1$};
				\node[below left] at (0,0) {$0$};
				\node[below] at (1,0) {$1$};
				\node[above left] at (0,1) {$1$};
				
				\node at (-0.58,0.87) {$\Omega_\alpha$};
				\node at (0.72,0.13) {$\tilde r=\tilde x^\alpha$};
				
				\coordinate (T0) at (\figL,0);
				\coordinate (T1) at (\figL,\figH);
				\coordinate (T2) at (\figM,\figH);
				\coordinate (T3) at (\figR,\figH);
				\coordinate (T4) at (\figR,\figS);
				
				\draw[guide] (T0) rectangle (T3);
				
				\draw[flow,caseIV] (T0)--node[midway,left=5pt] {$\mathrm{IV}$}(T1);
				\draw[flow,caseIII] (T1)--node[midway,above=5pt] {$\mathrm{III}$}(T2);
				\draw[flow,caseII] (T2)--node[midway,above=5pt] {$\mathrm{II}$}(T3);
				\draw[flow,caseI] (T3)--node[midway,left=5pt] {$\mathrm{I}$}(T4);
				
				\foreach \pt in {T0,T1,T2,T3}
				\fill (\pt) circle[radius=1.5pt];
				
				\draw[caseI,fill=white,line width=0.9pt] (T4) circle[radius=2.1pt];
				
				\node[below=5pt] at (T0) {$F(t,0)$};
				\node[below=6pt] at (T2) {$F(t,t)$};
				\node[right=5pt] at (T3) {$(t^\lambda,t^{\lambda\gamma})$};
				\node[right=5pt] at (T4) {$(t^\lambda,t^{\lambda\alpha})$};
				
				\node at (0,-0.20) {$F\bigl(\{\max\{x,r\}=t\}\bigr)$};
			\end{scope}
		\end{tikzpicture}
		\caption{A source nested rectangle and its image for $\delta>0$. The arrows indicate the order IV, III, II, I.}
		\label{fig:meridian-map}
	\end{figure}
	
	We now compute the derivatives and the Jacobian in each region. For $r>0$, the derivatives in the $n-2$ angular directions contribute the factor $\tilde r/r$, so
	\[
	|DF|\lesssim|\tilde x_x|+|\tilde x_r|+|\tilde r_x|+|\tilde r_r|+\frac{\tilde r}{r},
	\]
	and the Cartesian Jacobian is
	\[
	J_F=\left(\frac{\tilde r}{r}\right)^{n-2}\bigl(\tilde x_x\tilde r_r-\tilde x_r\tilde r_x\bigr).
	\]
	
	\medskip
	\noindent\textit{Case I.}
	Differentiating \eqref{eq:I} gives
	\[
	\tilde x_x=0,
	\qquad
	\tilde x_r=\lambda r^{\lambda-1},
	\qquad
	\tilde r_x=c\,r^{(n-1)\lambda\gamma-1}\tilde r^{2-n},
	\]
	and
	\[
	\tilde r_r=\tilde r^{2-n}\left[\lambda\alpha r^{(n-1)\lambda\alpha-1}+c\bigl((n-1)\lambda\gamma-1\bigr)x r^{(n-1)\lambda\gamma-2}\right].
	\]
	Since
	\[
	\tilde r^{n-1}=r^{(n-1)\lambda\alpha}+(n-1)c\,x\,r^{(n-1)\lambda\gamma-1},
	\]
	we have
	\[
	\begin{aligned}
		r|\tilde r_r|
		&\lesssim\tilde r^{2-n}\left[r^{(n-1)\lambda\alpha}+(n-1)c\,x\,r^{(n-1)\lambda\gamma-1}\right]\\
		&=\tilde r.
	\end{aligned}
	\]
	Moreover, in Case I we have $0<x\le r(1-r^{\lambda\delta})/((n-1)c)$, and hence
	\[
	(n-1)c\frac xr\le1-r^{\lambda\delta}.
	\]
	It follows that
	\[
	0<r^{\lambda\delta}+(n-1)c\frac xr\le1.
	\]
	Therefore,
	\[
	\frac{\tilde r}{r}
	=r^{\lambda\gamma-1}\left(r^{\lambda\delta}+(n-1)c\frac xr\right)^{1/(n-1)}
	\le r^{\lambda\gamma-1}.
	\]
	While
	\[
	\begin{aligned}
		\tilde r_x
		&=c\,r^{\lambda\gamma-1}\left(r^{\lambda\delta}+(n-1)c\frac xr\right)^{-(n-2)/(n-1)}\\
		&\lesssim r^{\lambda\gamma-1}\left(\frac xr+r^{\lambda\delta}\right)^{-(n-2)/(n-1)}.
	\end{aligned}
	\]
	It follows that
	\[
	|DF|\lesssim r^{\lambda-1}+r^{\lambda\gamma-1}\left(\frac xr+r^{\lambda\delta}\right)^{-(n-2)/(n-1)}.
	\]
	For the Jacobian,
	\[
	\begin{aligned}
		J_F
		&=-\left(\frac{\tilde r}{r}\right)^{n-2}
		\left(\lambda r^{\lambda-1}\right)
		\left(c\,r^{(n-1)\lambda\gamma-1}\tilde r^{2-n}\right)\\
		&=-\lambda c\,r^{\lambda+(n-1)\lambda\gamma-n}
		=-\lambda c.
	\end{aligned}
	\]
	
	\medskip
	\noindent\textit{Case II.}
	Differentiating \eqref{eq:II} gives
	\[
	\begin{aligned}
		\tilde x_x&=-\frac c\gamma r^{\lambda-1},\\
		\tilde x_r&=\lambda\left(1+\frac1{(n-1)\gamma}\right)r^{\lambda-1}
		-\frac{\lambda(1+\delta)}{(n-1)\gamma}r^{\lambda(1+\delta)-1}\\
		&\quad-\frac{c(\lambda-1)}{\gamma}x r^{\lambda-2},\\
		\tilde r_x&=0,
		\qquad
		\tilde r_r=\lambda\gamma r^{\lambda\gamma-1},
		\qquad
		\frac{\tilde r}{r}=r^{\lambda\gamma-1}.
	\end{aligned}
	\]
	Since $x\le r$, $r^{\lambda\delta}\le1$, and $\gamma\ge1$,
	\[
	|\tilde x_x|+|\tilde x_r|\lesssim r^{\lambda-1},
	\qquad
	|\tilde r_r|+\frac{\tilde r}{r}\lesssim r^{\lambda\gamma-1}\le r^{\lambda-1}.
	\]
	Thus
	\[
	|DF|\lesssim r^{\lambda-1}.
	\]
	Furthermore,
	\[
	\begin{aligned}
		J_F
		&=\left(r^{\lambda\gamma-1}\right)^{n-2}
		\left(-\frac c\gamma r^{\lambda-1}\right)
		\left(\lambda\gamma r^{\lambda\gamma-1}\right)\\
		&=-\lambda c\,r^{\lambda+(n-1)\lambda\gamma-n}
		=-\lambda c.
	\end{aligned}
	\]
	
	\medskip
	\noindent\textit{Case III.}
	Differentiating \eqref{eq:III} gives
	\[
	\begin{aligned}
		\tilde x_x
		&=x^{\lambda-1}\Bigg[\lambda+\frac{\lambda(1-nc)-\lambda(1+\delta)x^{\lambda\delta}}{(n-1)\gamma}\\
		&\hspace{5em}+\frac{c(\lambda-n+1)}{(n-1)\gamma}\left(\frac rx\right)^{n-1}\Bigg],\\
		\tilde x_r&=\frac c\gamma x^{\lambda-1}\left(\frac rx\right)^{n-2},\\
		\tilde r_x&=\lambda\gamma x^{\lambda\gamma-1},
		\qquad
		\tilde r_r=0,
		\qquad
		\frac{\tilde r}{r}=\frac{x^{\lambda\gamma}}r.
	\end{aligned}
	\]
	The defining inequalities of this region imply
	\[
	0<\left[\frac{(n-1)\alpha}{c(1+(n-1)\alpha)}\right]^{1/(n-1)}
	\le\frac rx\le1.
	\]
	Consequently,
	\[
	|\tilde x_x|+|\tilde x_r|\lesssim x^{\lambda-1},
	\qquad
	|\tilde r_x|+\frac{\tilde r}{r}\lesssim x^{\lambda\gamma-1}\le x^{\lambda-1},
	\]
	and hence
	\[
	|DF|\lesssim x^{\lambda-1}.
	\]
	The Jacobian is
	\[
	\begin{aligned}
		J_F
		&=-\left(\frac{x^{\lambda\gamma}}r\right)^{n-2}
		\left(\frac c\gamma x^{\lambda-1}\left(\frac rx\right)^{n-2}\right)
		\left(\lambda\gamma x^{\lambda\gamma-1}\right)\\
		&=-\lambda c\,x^{\lambda+(n-1)\lambda\gamma-n}
		=-\lambda c.
	\end{aligned}
	\]
	
	\medskip
	\noindent\textit{Case IV.}
	Differentiating \eqref{eq:IV} gives
	\[
	\begin{aligned}
		\tilde x_x&=-\frac{\lambda\bigl((n-1)\alpha+(1+\delta)x^{\lambda\delta}\bigr)}{1+(n-1)\alpha}x^{\lambda-1},
		\qquad
		\tilde x_r=0,\\
		\tilde r_x&=\frac{\tilde r}{x}\left[\lambda\gamma-1-\frac{\lambda\delta(1+\delta)x^{\lambda\delta}}{(n-1)\bigl((n-1)\alpha+(1+\delta)x^{\lambda\delta}\bigr)}\right],\\
		\tilde r_r&=\frac{\tilde r}{r}
		=x^{\lambda\gamma-1}\left[\frac{c(1+(n-1)\alpha)}{(n-1)\alpha+(1+\delta)x^{\lambda\delta}}\right]^{1/(n-1)}.
	\end{aligned}
	\]
	Since
	\[
	(n-1)\alpha\le(n-1)\alpha+(1+\delta)x^{\lambda\delta}\le(n-1)\alpha+1+\delta,
	\]
	the factors in brackets are bounded, and
	\[
	\frac{\tilde r}{r}\lesssim x^{\lambda\gamma-1},
	\qquad
	\frac{\tilde r}{x}=\frac rx\frac{\tilde r}{r}\lesssim x^{\lambda\gamma-1}.
	\]
	Therefore,
	\[
	|DF|\lesssim x^{\lambda-1}+x^{\lambda\gamma-1}\lesssim x^{\lambda-1}.
	\]
	Finally,
	\[
	\begin{aligned}
		J_F
		&=-\frac{\lambda\bigl((n-1)\alpha+(1+\delta)x^{\lambda\delta}\bigr)}{1+(n-1)\alpha}
		x^{\lambda-1}\left(\frac{\tilde r}{r}\right)^{n-1}\\
		&=-\lambda c\,x^{\lambda+(n-1)\lambda\gamma-n}
		=-\lambda c,
	\end{aligned}
	\]
	where we used
	\[
	\left(\frac{\tilde r}{r}\right)^{n-1}
	=x^{(n-1)(\lambda\gamma-1)}
	\frac{c(1+(n-1)\alpha)}{(n-1)\alpha+(1+\delta)x^{\lambda\delta}}.
	\]
	
	Combining these computations, we obtain $J_F=-\lambda c$ almost everywhere in $C$ and
	\[
	|DF|\lesssim
	\begin{cases}
		\displaystyle r^{\lambda-1}+r^{\lambda\gamma-1}\left(\frac xr+r^{\lambda\delta}\right)^{-(n-2)/(n-1)},
		&0<x<r,\\[1ex]
		x^{\lambda-1},
		&0\le r<x,
	\end{cases}
	\]
where the implicit constant depends only on $n,p,\alpha$. In cylindrical coordinates, the volume element is $r^{n-2}\,dx\,dr\,d\theta$. Integrating in the angular variables and applying the preceding derivative estimates separately on $0<r<x<1$ and $0<x<r<1$, we obtain
\[
\begin{aligned}
	\int_C|DF|^p
	&\lesssim\int_0^1\int_0^x x^{p(\lambda-1)}r^{n-2}\,dr\,dx\\
	&\quad+\int_0^1\int_0^r r^{p(\lambda-1)}r^{n-2}\,dx\,dr\\
	&\quad+\int_0^1 r^{n-2+p(\lambda\gamma-1)}\int_0^r\left(\frac xr+r^{\lambda\delta}\right)^{-\frac{p(n-2)}{n-1}}\,dx\,dr.
\end{aligned}
\]
The first two terms satisfy
\[
\begin{aligned}
	\int_0^1\int_0^x x^{p(\lambda-1)}r^{n-2}\,dr\,dx
	&=\frac1{n-1}\int_0^1 x^{n-1+p(\lambda-1)}\,dx,\\
	\int_0^1\int_0^r r^{p(\lambda-1)}r^{n-2}\,dx\,dr
	&=\int_0^1 r^{n-1+p(\lambda-1)}\,dr.
\end{aligned}
\]
For the last term, since $p(n-2)>n-1$, direct integration gives
\[
\begin{aligned}
	\int_0^r\left(\frac xr+r^{\lambda\delta}\right)^{-\frac{p(n-2)}{n-1}}\,dx
	&=\frac{(n-1)r}{p(n-2)-(n-1)}
	\left[r^{-\frac{\lambda\delta}{n-1}((n-2)p-(n-1))}-\left(1+r^{\lambda\delta}\right)^{1-\frac{p(n-2)}{n-1}}\right]\\
	&\lesssim r^{1-\frac{\lambda\delta}{n-1}((n-2)p-(n-1))}\\
	&=r^{1-\lambda(\alpha-\gamma)((n-2)p-(n-1))},
\end{aligned}
\]
where the last equality follows from $\delta=(n-1)(\alpha-\gamma)$. Substituting this estimate into the last term and combining the three contributions yields
\begin{equation}\label{eq:energy}
	\begin{aligned}
		\int_C|DF|^p
		&\lesssim\int_0^1 r^{n-1+p(\lambda-1)}\,dr\\
		&\quad+\int_0^1 r^{n-1+p(\lambda\gamma-1)-\lambda(\alpha-\gamma)((n-2)p-(n-1))}\,dr.
	\end{aligned}
\end{equation}

	The choice \eqref{eq:gamma} gives
	\[
	p(\gamma-1)=\bigl((n-2)p-(n-1)\bigr)(\alpha-\gamma),
	\]
	so the two exponents in \eqref{eq:energy} coincide. Hence
	\[
	\int_C|DF|^p\lesssim\int_0^1 t^{n-1+p(\lambda-1)}\,dt<\infty
	\]
	provided $n+p(\lambda-1)>0$, equivalently,
	\begin{equation}\label{eq:threshold}
		\alpha<\frac{(n-2)p^2+(n+1)p-n}{(p-n)((n-2)p-(n-1))}.
	\end{equation}
	Thus $F\in W^{1,p}(C;\mathbb R^n)$ under \eqref{eq:threshold}. Precomposing $F$ with a reflection and a dilation of the source yields an incompressible $W^{1,p}$-homeomorphism from $(\lambda c)^{1/n}C$ onto $\Omega_\alpha$.
\end{example}

\section{The von Koch snowflake domain}
	Let \(K\subset\mathbb{R}^2\) be the standard open von Koch snowflake domain.
	For a measurable set \(E\), write 
	\[
	  P(E)=|D\chi_E|(\mathbb{R}^2)
	\]
	for its total De Giorgi perimeter, allowing the value \(+\infty\).
	Set
	\[
	 d=\frac{\log 4}{\log 3},
	 \quad
	 \alpha=\frac{d-1}{2-d}
	        =\frac{\log 4-\log 3}{\log 9-\log 4}.
	\]
	It is well known that the von Koch snowflake curve has Hausdorff dimension $d$. 
	
	The following lemma provides an isoperimetric-type estimate. The proof is standard. We used ChatGPT to generate an initial argument, which we then checked carefully and revised.
	
	\begin{lemma}\label{lemma6}
	There exist constants \(C\), \(t_0>0\), such that for every measurable set \(E\subset K\), we have
	\[
	 |K\setminus E|<t<t_0
	 \quad\Longrightarrow\quad
	 P(E)\ge C t^{-\alpha}.
	\]
	
	\end{lemma}
	
	\begin{proof}
	We first normalize the initial equilateral triangle to have side length $1$.
	Other normalizations follow by dilation. Let $K_n$ denote the $n$th
	polygonal approximation of the snowflake $K$, with $K_0$ being the
	initial triangle.
	
	At step $n\ge1$, the construction adds
	\[
	N_n=3\cdot4^{n-1}
	\]
	equilateral triangles $T_{n,j}$, $1\le j\le N_n$, of side length
	$r_n=3^{-n}$. Their interiors are pairwise disjoint and contained
	in $K$, and each triangle has area
	\[
	|T_{n,j}|=\frac{\sqrt3}{4}r_n^2.
	\]
	Let $z_{n,j}$ be the barycenter of $T_{n,j}$ and put
	\[
	D_{n,j}=B(z_{n,j},r_n).
	\]
	These open disks contain the corresponding triangles.
	Figure~\ref{fig:snowflake-disks} illustrates the construction for $n=2$.
	There exists a constant $b>0$, independent of $n$, such that
	\begin{equation}\label{eq:geometry}
		|D_{n,j}\setminus K|\ge b r_n^2,
		\qquad
		\sum_{j=1}^{N_n}\chi_{D_{n,j}}(x)\le1
		\quad \text{for }x\in\mathbb{R}^2.
	\end{equation}
	
	\begin{figure}[htbp]
		\centering
		\resizebox{0.60\linewidth}{!}{%
			\begin{tikzpicture}[
				x=6cm,y=6cm,line cap=round,line join=round,font=\small]
				\pgfmathsetmacro{\snowheight}{sqrt(3)/2}
				\pgfmathsetmacro{\snowradius}{1/9}
				\pgfmathsetmacro{\snowinradius}{sqrt(3)/54}
				
				\foreach \snowidx/\snowx/\snowy in {
					0/0/0,1/1/0,2/1.5/-1,3/2/0,
					4/3/0,5/2.5/1,6/3/2,7/2/2,
					8/1.5/3,9/1/2,10/0/2,11/.5/1}{
					\coordinate (V\snowidx)
					at ({\snowx/3},{\snowy*\snowheight/3});
				}
				\coordinate (V12) at (V0);
				\fill[gray!20]
				(V0)--(V1)--(V2)--(V3)--(V4)--(V5)--(V6)--
				(V7)--(V8)--(V9)--(V10)--(V11)--cycle;
				
				\foreach \snowidx in {0,...,11}{
					\pgfmathtruncatemacro{\snownext}{\snowidx+1}
					\coordinate (A\snowidx)
					at ($(V\snowidx)!{1/3}!(V\snownext)$);
					\coordinate (B\snowidx)
					at ($(V\snowidx)!{2/3}!(V\snownext)$);
					\coordinate (P\snowidx)
					at ($(A\snowidx)!1!-60:(B\snowidx)$);
					\coordinate (H\snowidx)
					at ($(A\snowidx)!.5!(B\snowidx)$);
					\coordinate (Z\snowidx)
					at ($(H\snowidx)!{1/3}!(P\snowidx)$);
					\fill[gray!20]
					(A\snowidx)--(P\snowidx)--(B\snowidx)--cycle;
					\draw[black!65,thin]
					(V\snowidx)--(A\snowidx)--(P\snowidx)--
					(B\snowidx)--(V\snownext);
					\draw[black!35,thin] (A\snowidx)--(B\snowidx);
				}
				
				\foreach \snowidx in {0,...,11}{
					\draw[blue!70!black,thick,dashed]
					(Z\snowidx) circle[radius=\snowradius];
					\filldraw[fill=teal!15,draw=teal!70!black,thin]
					(Z\snowidx) circle[radius=\snowinradius];
					\fill (Z\snowidx) circle[radius=.004];
				}
				\node at (.5,{sqrt(3)/6}) {$K_2$};
				\node[text=blue!70!black] at (.96,-.16) {$D_{2,j}$};
				\draw[blue!70!black]
				(.86,-.14)--($(Z3)+(0,-\snowradius)$);
			\end{tikzpicture}%
		}
		\caption{The second polygonal approximation $K_2$ and the disks
			associated with the twelve added triangles $T_{2,j}$.
			The dashed circles bound the pairwise disjoint open disks
			$D_{2,j}=B(z_{2,j},r_2)$; some of these circles are externally
			tangent. The smaller shaded disks are the inscribed disks
			$B(z_{2,j},\rho r_2)$, where $\rho=\sqrt{3}/6$.}
		\label{fig:snowflake-disks}
	\end{figure}
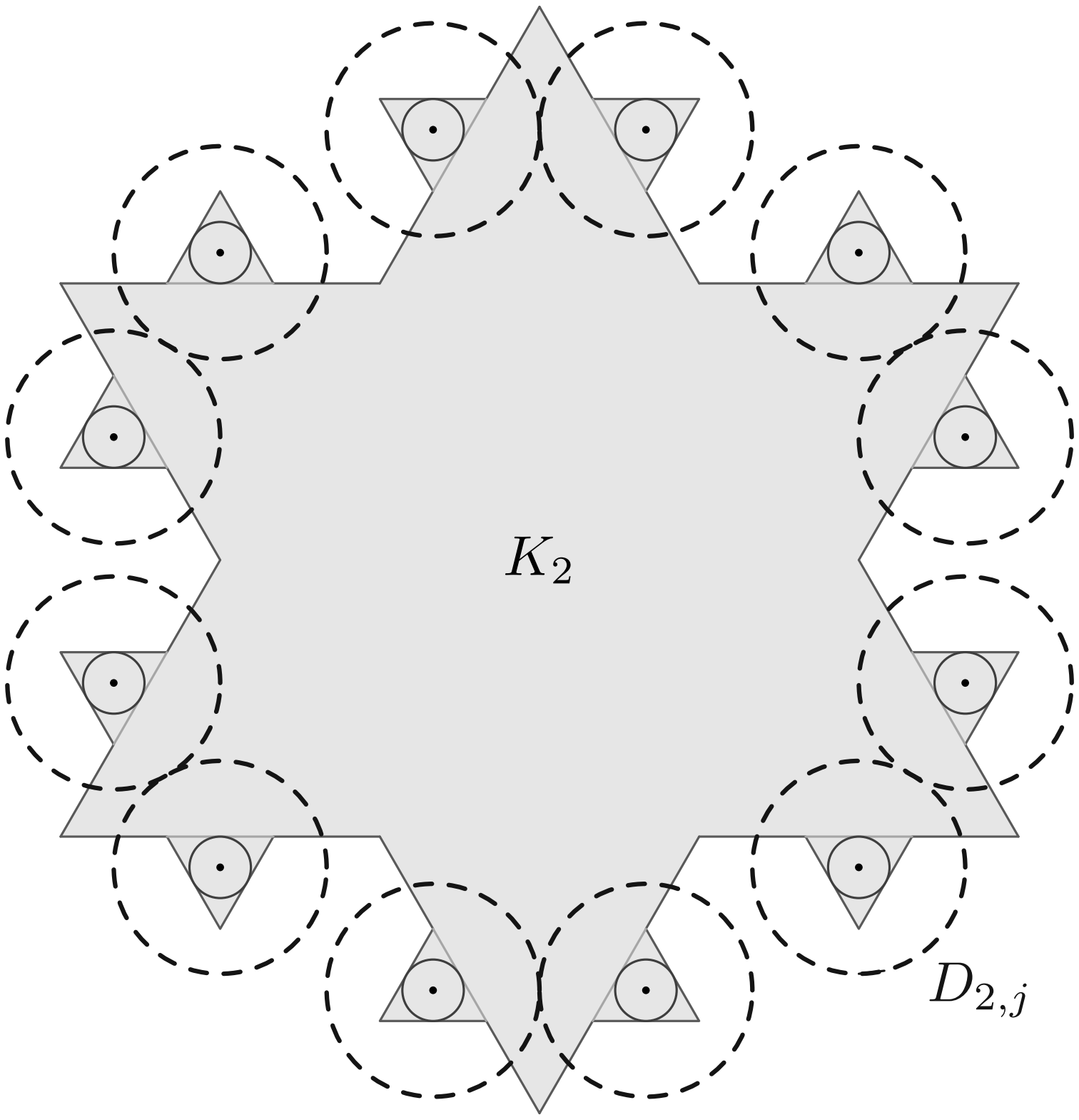
	
	For the first assertion, the exterior-disk construction for the
	snowflake provides an open disk $E_{n,j}$ of radius $c r_n$ outside
	$K$, tangent at the outward vertex $P_{n,j}$ of $T_{n,j}$, with its
	center on the ray from $z_{n,j}$ through $P_{n,j}$.
	This construction is recorded in
	\cite[Section~3.3, equation~(3.11)]{Lombardini};
	one may take $c=1/1000$. Since
	\[
	|P_{n,j}-z_{n,j}|=\frac{r_n}{\sqrt3},
	\qquad
	\frac1{\sqrt3}+2c<1,
	\]
	we have $E_{n,j}\subset D_{n,j}\setminus K$. Thus the first
	assertion holds with $b=\pi c^2$.
	
	For the second assertion, from Figure~\ref{fig:snowflake-disks}, we see that for adjacent points $z_{n,i}$ and $z_{n,j}$,
	\[
	|z_{n,i}-z_{n,j}|=2r
	\quad\text{or}\quad
	|z_{n,i}-z_{n,j}|=\frac4{\sqrt3}r.
	\]

	Hence $|z_{n,i}-z_{n,j}|\ge2r_n$ whenever $i\ne j$.
	The open disks $D_{n,j}$ are therefore pairwise disjoint,
	which proves the second assertion in \eqref{eq:geometry}.
	
	Put \(\delta=|K\setminus E|\). Call a triangle \(T_{n,j}\) good if
	\[
	 |E\cap T_{n,j}|\ge \frac{\sqrt{3}/4}{2}r_n^2.
	\]
	Otherwise, call the triangle bad. The number $n$ will be fixed later. Every bad triangle contributes at least \(\sqrt{3}/8 r_n^2\) to the
	missing area. Since the triangles are disjoint up to null sets,
	\[
	 \#\{j:j\text{ is bad}\}\le\frac{8\delta}{\sqrt{3} r_n^2}.
	\]
	Consequently, if
	\begin{equation}\label{eq:small-deficit}
	 \delta\le\frac{\sqrt{3}}{16}N_n r_n^2,
	\end{equation}
	at least \(N_n/2\) indices are good. For each good index,
	\[
	 |E\cap D_{n,j}|\ge\frac{\sqrt{3}}{8}r_n^2,
	 \quad
	 |D_{n,j}\setminus E|
	 \ge |D_{n,j}\setminus K|\ge b r_n^2.
	\]
	The relative isoperimetric inequality in a disk yields
	\[
	 P(E;D_{n,j})
	 \geq c_{\mathrm{iso}}
	       \min\bigl\{|E\cap D_{n,j}|,\,
	                   |D_{n,j}\setminus E|\bigr\}^{1/2}
	 \geq c_*r_n,
	\]
	where \(c_*=c_{\mathrm{iso}}\min\{\sqrt{3}/8,b\}^{1/2}>0\) is independent
	of \(E,n,j\). Using the overlap bound in \eqref{eq:geometry},
	\[
	 P(E)
	 \ge \sum_{j\text{ good}}P(E;D_{n,j})
	 \ge\frac{c_*}{2}N_n r_n.
	\]
	Since
	\[
	 N_n r_n=\frac34(4/3)^n,
	 \quad
	 \frac{\sqrt{3}/4}{4}N_n r_n^2=\frac{3\sqrt{3}/4}{16}(4/9)^n,
	\]
	there is a constant \(c_1>0\) such that
	\begin{equation}\label{eq:scale-bound}
	 P(E)\ge c_1(4/3)^n
	 \quad\text{whenever}\quad
	 \delta\le A q^n,
	 \quad A=\frac{3\sqrt3/4}{16},\quad q=\frac49.
	\end{equation}
	
	Take \(t_0=Aq\). Given \(0<t<t_0\), choose the largest integer
	\(n\ge1\) such that \(t\le Aq^n\). Then
	\[
	 Aq^{n+1}<t\le Aq^n.
	\]
	If \(\delta<t\), \eqref{eq:scale-bound} applies. The identity
	\(q^{-\alpha}=4/3\) therefore gives
	\[
	 P(E)\ge c_1(q^n)^{-\alpha}
	          \ge c_1(Aq)^\alpha t^{-\alpha}.
	\]
	\end{proof}
	\begin{remark}
	Let \(K_n\) be the interior of the polygonal snowflake after
	\(n\) construction steps, with \(K_0\) the initial triangle.
	The elementary perimeter and area formulas give
	\[
	P(K_n)=3(4/3)^n,
	\quad
	\delta_n:=|K\setminus K_n|
	=Bq^n,\quad B=\frac{3\sqrt{3}}{20}.
	\]
	Indeed, the area added at step \(k\ge1\) is
	\((3\sqrt3/16)q^k\); summing the tail after step \(n\) gives the
	displayed deficit. Thus
	\[
	P(K_n)=3B^\alpha\delta_n^{-\alpha}.
	\]
	For sufficiently small \(t>0\), choose the smallest \(n\) with
	\(\delta_n<t\). Then \(\delta_{n-1}\ge t\), so
	\(qt\le\delta_n<t\), and hence
	\[
	C t^{-\alpha}\leq P(K_n)
	\le 3B^\alpha q^{-\alpha}t^{-\alpha}.
	\]
	Together with the lower bound, this proves the asserted asymptotic
	comparison and the optimality of the exponent. 
	
	\end{remark}
	\begin{theorem}
		If $p\geq \frac1\alpha$, then there is no homeomorphism from a unit disk to a standard von Koch snowflake $K$ with constant Jacobian in $W^{1,p}(\mathbb D; \mathbb R^2)$.
	\end{theorem}

\begin{proof}
	Suppose, for contradiction, that there exists an incompressible homeomorphism \(f\in W^{1,p}\) for some \(p\geq\alpha^{-1}\). Let
	\[
	E_r=f(B(0,r)).
	\]
	Since \(p>2\), the area formula applies to the Sobolev homeomorphism \(f\), giving
	\[
	|E_r|=c\pi r^2,
	\quad
	|K|=c\pi.
	\]
	Consequently, as \(r\to1^{-}\),
	\[
	\delta_r:=|K\setminus E_r|
	=c\pi(1-r^2)\sim 1-r.
	\]
	By Lemma \ref{lemma6}, we obtain
	\[
	P(E_r)\gtrsim (1-r)^{-\alpha}.
	\]

	By the ACL property of functions in Sobolev spaces, for almost every \(r\), the restriction \(f|_{\partial B_r}\) is
	absolutely continuous, and its image is \(\partial E_r\). Hence
	\[
	P(E_r)\le \int_{\partial B_r}|Df|\,ds.
	\]
	By H\"older's inequality, for \(r\) sufficiently close to \(1\),
	\[
	\int_{\partial B_r}|Df|^p\,ds
	\ge
	\frac{P(E_r)^p}{(2\pi r)^{p-1}}
	\gtrsim (1-r)^{-p\alpha}.
	\]
	Integrating with respect to \(r\), we find
	\[
	\int_{\mathbb D}|Df|^p\,dx
	\gtrsim
	\int_{r_0}^{1}(1-r)^{-p\alpha}\,dr.
	\]
	Since the left-hand side is finite, the integral on the right
	must converge. This requires \(p\alpha<1\), which is a contradiction, so such $f$ does not exist.
	\end{proof}
	
	\begin{theorem}\label{koch1}
	Let $K\subset\mathbb R^2$ be the von Koch snowflake, and let $T\subset\mathbb R^2$ be an open equilateral triangle. Suppose they have the same area. There exists an incompressible homeomorphism
	\[
	f:T \to K,
	\]
	which is piecewise affine on a countable, locally finite
	triangulation of $T$ and 
		\[
		f\in W^{1,p}(T;\mathbb R^2),\quad \text{for } 1\le p<\frac1\alpha.
		\]
	\end{theorem}
	
	Before starting to prove this theorem, recall a lemma from \cite{Saalfeld2001}.
	\begin{lemma}\label{ape}
		Let $P,Q\subset\mathbb{R}^{2}$ be closed polygonal regions bounded
		by simple closed polygonal curves, and suppose that
		\[
		\mathcal{L}^{2}(P)=\mathcal{L}^{2}(Q)>0.
		\]
		Then every piecewise affine homeomorphism
		$h:\partial P\to\partial Q$ extends to a homeomorphism
		$H:P\to Q$ that is affine on each triangle of a finite
		triangulation of $P$ and $|J_{H}|=1$ almost everywhere in the interior of $P$.
		If $h$ preserves the induced boundary orientations, then $H$
		is orientation-preserving and $\det DH=1$ almost everywhere.
	\end{lemma}
	
\begin{proof}[Proof of Theorem~\ref{koch1}]
	We use the decomposition of the von Koch snowflake domain in \cite[Appendix]{KW}, which consists of a central closed six-pointed star and two kinds of self-similar shapes, called trousers and palaces. We further divide trousers into two parts to get our decomposition. See Figure~\ref{p1}.
	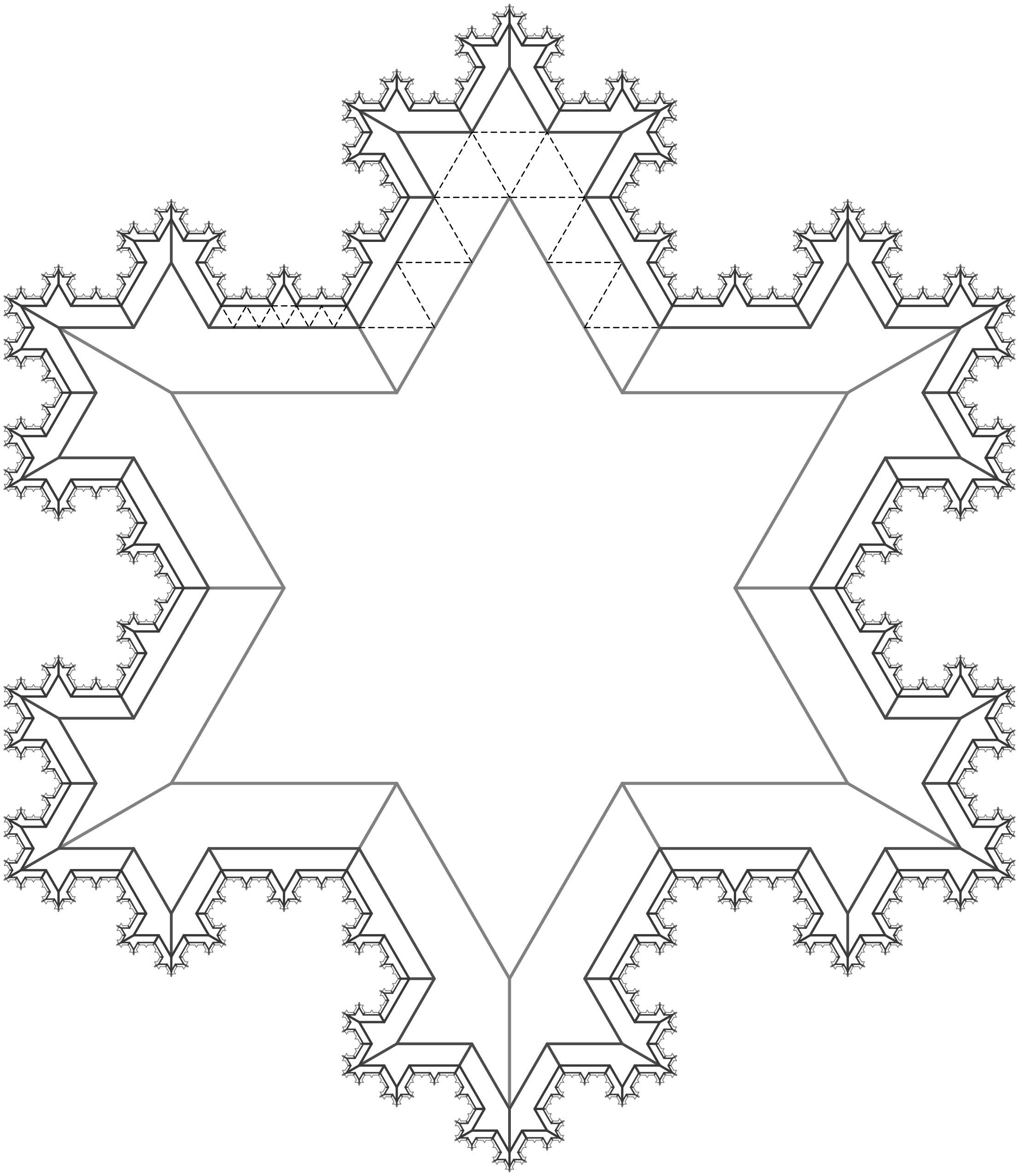
\begin{figure}[htbp]
		\centering
		\begingroup
		\def\sfdecompedge#1#2#3#4#5#6{%
			\begingroup
			\pgfmathsetmacro{\sfdlength}{#2}%
			\ifnum#1=0\relax
			\draw[sfd boundary] ({(#4)*(#3)},{#3}) -- ({\sfdlength-(#5)*(#3)},{#3});
			\ifnum#6=1\relax
			\draw[sfd connector] ({(#4)*(#3)},{#3}) -- ({(#4)*(#3)/3},{(#3)/3});
			\fi
			\else
			\pgfmathtruncatemacro{\sfdnext}{#1-1}%
			\pgfmathsetmacro{\sfdthird}{\sfdlength/3}%
			\begin{scope}
				\pgfmathtruncatemacro{\sfdfirstconnect}{(\sfdlevel==0 && \sfdangle==0) ? 0 : #6}
				\sfdecompedge{\sfdnext}{\sfdthird}{#3}{#4}{-1/sqrt(3)}{\sfdfirstconnect}
			\end{scope}
			\begin{scope}[shift={({\sfdlength/3},0)},rotate=-60]
				\sfdecompedge{\sfdnext}{\sfdthird}{#3}{-1/sqrt(3)}{sqrt(3)}{#6}
			\end{scope}
			\begin{scope}[shift={({\sfdlength/2},{-sqrt(3)*\sfdlength/6})},rotate=60]
				\sfdecompedge{\sfdnext}{\sfdthird}{#3}{sqrt(3)}{-1/sqrt(3)}{#6}
			\end{scope}
			\begin{scope}[shift={({2*\sfdlength/3},0)}]
				\sfdecompedge{\sfdnext}{\sfdthird}{#3}{-1/sqrt(3)}{#5}{#6}
			\end{scope}
			\fi
			\endgroup
		}
		\resizebox{0.88\linewidth}{!}{%
			\begin{tikzpicture}[line cap=round,line join=round]
				\foreach \sfdlevel/\sfdcolour/\sfdwidth in {
					0/orange!85!black/0.45,
					1/green!50!black/0.40,
					2/red!75!black/0.34,
					3/red!75!black/0.22,
					4/violet!65/0.12}{%
					\pgfmathtruncatemacro{\sfddepth}{\sfdlevel+1}
					\pgfmathsetmacro{\sfdoffset}{0.5/pow(3,\sfdlevel)}
					\pgfmathtruncatemacro{\sfdconnect}{\sfdlevel<4 ? 1 : 0}
					\tikzset{
						sfd boundary/.style={draw=\sfdcolour,line width=\sfdwidth pt},
						sfd connector/.style={draw=\sfdcolour,line width=\sfdwidth pt}
					}
					\foreach \sfdangle in {0,120,240}{%
						\begin{scope}[rotate=\sfdangle]
							\begin{scope}[shift={(0,3)},rotate=-120]
								\sfdecompedge{\sfddepth}{3*sqrt(3)}{\sfdoffset}{sqrt(3)}{sqrt(3)}{\sfdconnect}
							\end{scope}
						\end{scope}
					}
				}
				
				\begin{scope}[shift={({-4/(3*sqrt(3))},{4/3})},rotate=180,scale={2/(9*sqrt(3))}]
					\draw[black,line width=0.18pt,dash pattern=on 0.8pt off 0.6pt]
					(0.5,{-sqrt(3)/2})--(1,0)--(1.5,{-sqrt(3)/2})--(2,0)--(2.5,{-sqrt(3)/2})--(3,0)--(3.5,{-sqrt(3)/2})--(4,0)--(4.5,{-sqrt(3)/2})--(5,0)--(5.5,{-sqrt(3)/2});
					\draw[black,line width=0.18pt,dash pattern=on 0.8pt off 0.6pt]
					(2.5,{-sqrt(3)/2})--(3.5,{-sqrt(3)/2});
				\end{scope}
				
				\begin{scope}[shift={(0,2)},xscale={1/(3*sqrt(3))},yscale={1/3}]
					\draw[black,line width=0.18pt,dash pattern=on 0.8pt off 0.6pt]
					(-4,-2)--(-2,-2)
					(2,-2)--(4,-2)
					(-3,-1)--(-1,-1)
					(1,-1)--(3,-1)
					(-2,0)--(2,0)
					(-1,1)--(1,1)
					(-2,-2)--(-3,-1)
					(2,-2)--(3,-1)
					(-1,-1)--(-2,0)--(-1,1)--(0,0)--(1,1)--(2,0)--(1,-1);
				\end{scope}
			\end{tikzpicture}%
		}
		\endgroup
		\caption{Decomposition of the von Koch snowflake}
		\label{p1}
	\end{figure}

	Each half-trouser has three half-trouser children and one palace child. Each palace has two half-trouser children and two palace children. Thus every tile has exactly four children, and at each generation, the figure is scaled down by a factor of \(1/3\). Label the tiles in clockwise order by
		\[
		K_{n,j},
		\quad
		n\ge0,
		\quad
		0\le j<12\cdot4^n,
		\]
		
	Because the scale factor is $\frac 13$, we have $|K_{n,j}|\sim 9^{-n}$. In the same generation, each palace consists of $12$ equilateral triangles, while each half-trouser consists of $8$ equilateral triangles, see also Figure~\ref{p1}. Thus the ratio of their area  is $3:2$. By dilating $T$ and $K$ simultaneously, we may arrange that the two standard tiles in the first generation have areas $\frac{80}9$ and $\frac{40}3$, respectively. Consequently,
		\begin{equation}
			\label{eq:target-area}
			|K_{n,j}|=9^{-n}
			\begin{cases}
				\frac{80}9,&K_{n,j}\text{ is a half-trouser tile},\\[2pt]
				\frac{40}3,&K_{n,j}\text{ is a palace tile}.
			\end{cases}
		\end{equation}
		
		For a tile, generally we do not know what its parent and two neighboring siblings are. We only know what its children are, so the strategy here is to rearrange area between parents and their children. Set $q=4/9$. We first construct some tiles in the rectangle
		\[
		(s,t)\in(0,12)\times(0,17),
		\]
		see Figure~\ref{koch:fig:flat-division}, and then transfer them to $T$. Write
		\[
		I_{n,j}=[j4^{-n},(j+1)4^{-n}].
		\]
		The four child intervals $I_{n+1,4j},\ I_{n+1,4j+1},\ I_{n+1,4j+2}$ and   $I_{n+1,4j+3}$ correspond, in order, to the four children of
		$K_{n,j}$.
		
		On each $\{I_{n,j}\}$, define a continuous piecewise linear function $h_n$ as
		follows: its value at both endpoints is $17q^n$, its value at the midpoint is
		\begin{equation}
			\label{eq:height-definition}
			h_n\bigl((j+\tfrac12)4^{-n}\bigr)
			=
			\begin{cases}
				17q^n,&K_{n,j}\text{ is a half-trouser tile},\\
				27q^n,&K_{n,j}\text{ is a palace tile}.
			\end{cases}
		\end{equation}
		
		And it is linear on each half-interval. See Figure~\ref{koch:fig:flat-division}. Moreover,
		\[
		17q^n\le h_n\le27q^n,\quad h_{n+1}\le27q^{n+1}=12q^n \le h_n-5q^n,
		\]
		All twelve initial tiles are half-trouser tiles, hence $h_0\equiv17$.
		
		For the moment, use the notation
		\begin{equation}
			\label{eq:source-tile}
			T_{n,j}
			=
			\bigl\{(s,t):s\in I_{n,j},\quad
			h_{n+1}(s)<t<h_n(s)\bigr\}
		\end{equation}

		Since $|I_{n,j}|=4^{-n}$ and $q=4/9$, we have $4^{-n}q^n=9^{-n}$. If $K_{n,j}$ is a half-trouser tile, then $h_n\equiv17q^n$ on $I_{n,j}$, and hence
		\[
		\int_{I_{n,j}}h_n(s)\,ds=17q^n4^{-n}=17\cdot9^{-n}.
		\]
		If $K_{n,j}$ is a palace tile, then $h_n$ is linear on each half of $I_{n,j}$, with value $17q^n$ at both endpoints and $27q^n$ at the midpoint. Integrating over the two half-intervals therefore gives
		\[
		\int_{I_{n,j}}h_n(s)\,ds
		=2\cdot\frac{4^{-n}}{2}\cdot\frac{17q^n+27q^n}{2}
		=22\cdot9^{-n}.
		\]
		
		The four child intervals $I_{n+1,4j+k}$, $k=0,1,2,3$, have disjoint interiors and satisfy
		\[
		I_{n,j}=\bigcup_{k=0}^{3}I_{n+1,4j+k}.
		\]
		Since $h_{n+1}<h_n$, the definition of $T_{n,j}$ yields
		\[
		\begin{aligned}
			|T_{n,j}|
			&=\int_{I_{n,j}}h_n(s)\,ds-\int_{I_{n,j}}h_{n+1}(s)\,ds\\
			&=\int_{I_{n,j}}h_n(s)\,ds-\sum_{k=0}^{3}\int_{I_{n+1,4j+k}}h_{n+1}(s)\,ds.
		\end{aligned}
		\]
		Applying the preceding integral formulas at generation $n+1$, each half-trouser child contributes $17\cdot9^{-(n+1)}$ to the sum, while each palace child contributes $22\cdot9^{-(n+1)}$.
		
		If $K_{n,j}$ is a half-trouser tile, it has three half-trouser children and one palace child. Consequently,
		\[
		\begin{aligned}
			|T_{n,j}|
			&=17\cdot9^{-n}-(3\cdot17+22)9^{-(n+1)}\\
			&=9^{-n}\left(17-\frac{73}{9}\right)\\
			&=\frac{80}{9}\,9^{-n}
			=|K_{n,j}|.
		\end{aligned}
		\]
		If $K_{n,j}$ is a palace tile, it has two half-trouser children and two palace children. Thus,
		\[
		\begin{aligned}
			|T_{n,j}|
			&=22\cdot9^{-n}-(2\cdot17+2\cdot22)9^{-(n+1)}\\
			&=9^{-n}\left(22-\frac{78}{9}\right)\\
			&=\frac{40}{3}\,9^{-n}
			=|K_{n,j}|.
		\end{aligned}
		\]
		In both cases, the last equality follows from \eqref{eq:target-area}. Therefore, $|T_{n,j}|=|K_{n,j}|$ for every $n,j$.

		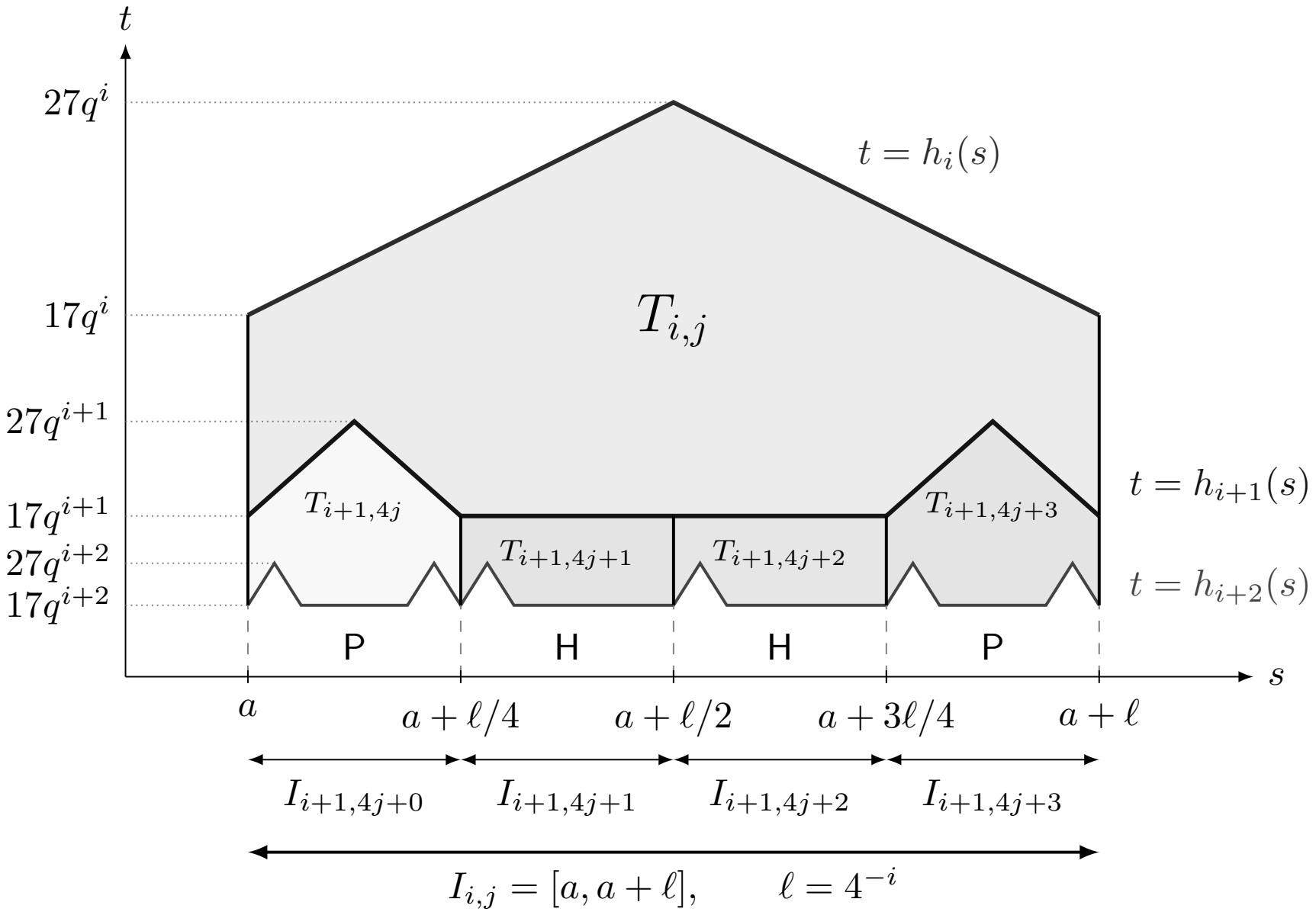
\begin{figure}[htbp]
			\centering
			\resizebox{0.7\linewidth}{!}{%
				\begin{tikzpicture}[x=1cm,y=1cm,font=\small,>=latex]
				
					\fill[orange!18]
					(0,3.4)--(4,5.4)--(8,3.4)--(8,{68/45})
					--(7,2.4)--(6,{68/45})--(2,{68/45})
					--(1,2.4)--(0,{68/45})--cycle;
					
					\foreach \x/\col in {0/yellow!25,6/red!15}{
						\begin{scope}[shift={(\x,0)}]
							\fill[\col]
							(0,{68/45})--(1,2.4)--(2,{68/45})
							--(2,{272/405})--(1.75,{16/15})
							--(1.5,{272/405})--(.5,{272/405})
							--(.25,{16/15})--(0,{272/405})--cycle;
						\end{scope}
					}
					
					\foreach \x/\col in {2/blue!12,4/teal!15}{
						\begin{scope}[shift={(\x,0)}]
							\fill[\col]
							(0,{68/45})--(2,{68/45})
							--(2,{272/405})--(.5,{272/405})
							--(.25,{16/15})--(0,{272/405})--cycle;
						\end{scope}
					}
					
					\draw[->] (-1.15,0)--(9.45,0) node[right] {$s$};
					\draw[->] (-1.15,0)--(-1.15,5.95) node[above] {$t$};
					
					\draw[densely dotted,gray]
					(-1.15,5.4)--(4,5.4);
					\draw[densely dotted,gray]
					(-1.15,3.4)--(0,3.4);
					\draw[densely dotted,gray]
					(-1.15,2.4)--(1,2.4);
					\draw[densely dotted,gray]
					(-1.15,{68/45})--(0,{68/45});
					\draw[densely dotted,gray]
					(-1.15,{16/15})--(.25,{16/15});
					\draw[densely dotted,gray]
					(-1.15,{272/405})--(0,{272/405});
					
					\node[left] at (-1.15,5.4) {$27q^i$};
					\node[left] at (-1.15,3.4) {$17q^i$};
					\node[left] at (-1.15,2.4) {$27q^{i+1}$};
					\node[left] at (-1.15,{68/45}) {$17q^{i+1}$};
					\node[left] at (-1.15,{16/15}) {$27q^{i+2}$};
					\node[left] at (-1.15,{272/405}) {$17q^{i+2}$};
					
					\draw[very thick,violet!85!black]
					(0,3.4)--(4,5.4)--(8,3.4);
					
					\draw[very thick,blue!70!black]
					(0,{68/45})--(1,2.4)--(2,{68/45})
					--(6,{68/45})--(7,2.4)--(8,{68/45});
					
					\draw[thick,teal!75!black]
					(0,{272/405})
					--(.25,{16/15})--(.5,{272/405})
					--(1.5,{272/405})--(1.75,{16/15})
					--(2,{272/405})
					--(2.25,{16/15})--(2.5,{272/405})
					--(4,{272/405})
					--(4.25,{16/15})--(4.5,{272/405})
					--(6,{272/405})
					--(6.25,{16/15})--(6.5,{272/405})
					--(7.5,{272/405})--(7.75,{16/15})
					--(8,{272/405});
					
					\draw[thick] (0,{68/45})--(0,3.4);
					\draw[thick] (8,{68/45})--(8,3.4);
					
					\foreach \x in {0,2,4,6,8}{
						\draw[thick]
						(\x,{272/405})--(\x,{68/45});
					}
					
					\node[violet!85!black,above right]
					at (5.6,4.6) {$t=h_i(s)$};
					\node[blue!70!black,right]
					at (8.15,1.8) {$t=h_{i+1}(s)$};
					\node[teal!75!black,right]
					at (8.15,.85) {$t=h_{i+2}(s)$};
					
					\node[font=\Large]
					at (4,3.35) {$T_{i,j}$};
					
					\node[font=\scriptsize]
					at (1,1.60) {$T_{i+1,4j}$};
					\node[font=\scriptsize]
					at (3,1.15) {$T_{i+1,4j+1}$};
					\node[font=\scriptsize]
					at (5,1.15) {$T_{i+1,4j+2}$};
					\node[font=\scriptsize]
					at (7,1.60) {$T_{i+1,4j+3}$};
					
					\foreach \x in {0,2,4,6,8}{
						\draw[dashed,gray]
						(\x,0)--(\x,{272/405});
						\draw (\x,.06)--(\x,-.06);
					}
					
					\node[below] at (0,-.08) {$a$};
					\node[below] at (2,-.08) {$a+\ell/4$};
					\node[below] at (4,-.08) {$a+\ell/2$};
					\node[below] at (6,-.08) {$a+3\ell/4$};
					\node[below] at (8,-.08) {$a+\ell$};
					
					\foreach \x/\kind in {1/P,3/H,5/H,7/P}
					\node at (\x,.28) {$\mathsf{\kind}$};
					
					\foreach \k/\xa/\xb/\xc in
					{0/0/2/1,1/2/4/3,2/4/6/5,3/6/8/7}{
						\draw[<->] (\xa,-.78)--(\xb,-.78);
						\node[below] at (\xc,-.83)
						{$I_{i+1,4j+\k}$};
					}
					
					\draw[<->,thick] (0,-1.65)--(8,-1.65)
					node[midway,below]
					{$I_{i,j}=[a,a+\ell],\qquad \ell=4^{-i}$};
					
				\end{tikzpicture}%
			}
			\caption{Construction of $T_{i,j}$ and its four child tiles,
				illustrated for a palace tile.
				Here $a=j4^{-i}$ and $q=4/9$.
				The parent tile lies between $h_{i+1}$ and $h_i$.
				The four colored child tiles $T_{i+1,4j+k}$,
				$k=0,1,2,3$, lie between $h_{i+2}$ and $h_{i+1}$
				over their respective subintervals, and have types
				$\mathsf P,\mathsf H,\mathsf H,\mathsf P$.
				Here $\mathsf P$ denotes a palace and $\mathsf H$
				a half-trouser. The graph of $h_{i+2}$ uses the child
				orders $\mathsf P,\mathsf H,\mathsf H,\mathsf P$
				for a palace and $\mathsf P,\mathsf H,\mathsf H,\mathsf H$
				for a half-trouser.}
			\label{koch:fig:flat-division}
		\end{figure}

	Assume that $K_{0,i}$ is a palace and $K_{0,j}$ is a half-trouser. With the notation in Figure~\ref{koch:fig:edges}, we first prescribe the boundary maps by sending $v_k$ to $v_k'$ for $k=1,\ldots,10$ in the palace case and $k=1,\ldots,8$ in the half-trouser case, and extending affinely along each boundary segment between consecutive labeled points. This defines orientation-preserving piecewise affine boundary homeomorphisms. Since the corresponding tiles have equal areas, Lemma~\ref{ape} yields piecewise affine homeomorphisms $F_P:T_{0,i}\to K_{0,i}$ and $F_H:T_{0,j}\to K_{0,j}$ extending these prescribed boundary maps, with $J_{F_P}=1$ and $J_{F_H}=1$ almost everywhere in their respective domains, and each has the Lipschitz constant $L$.
		
	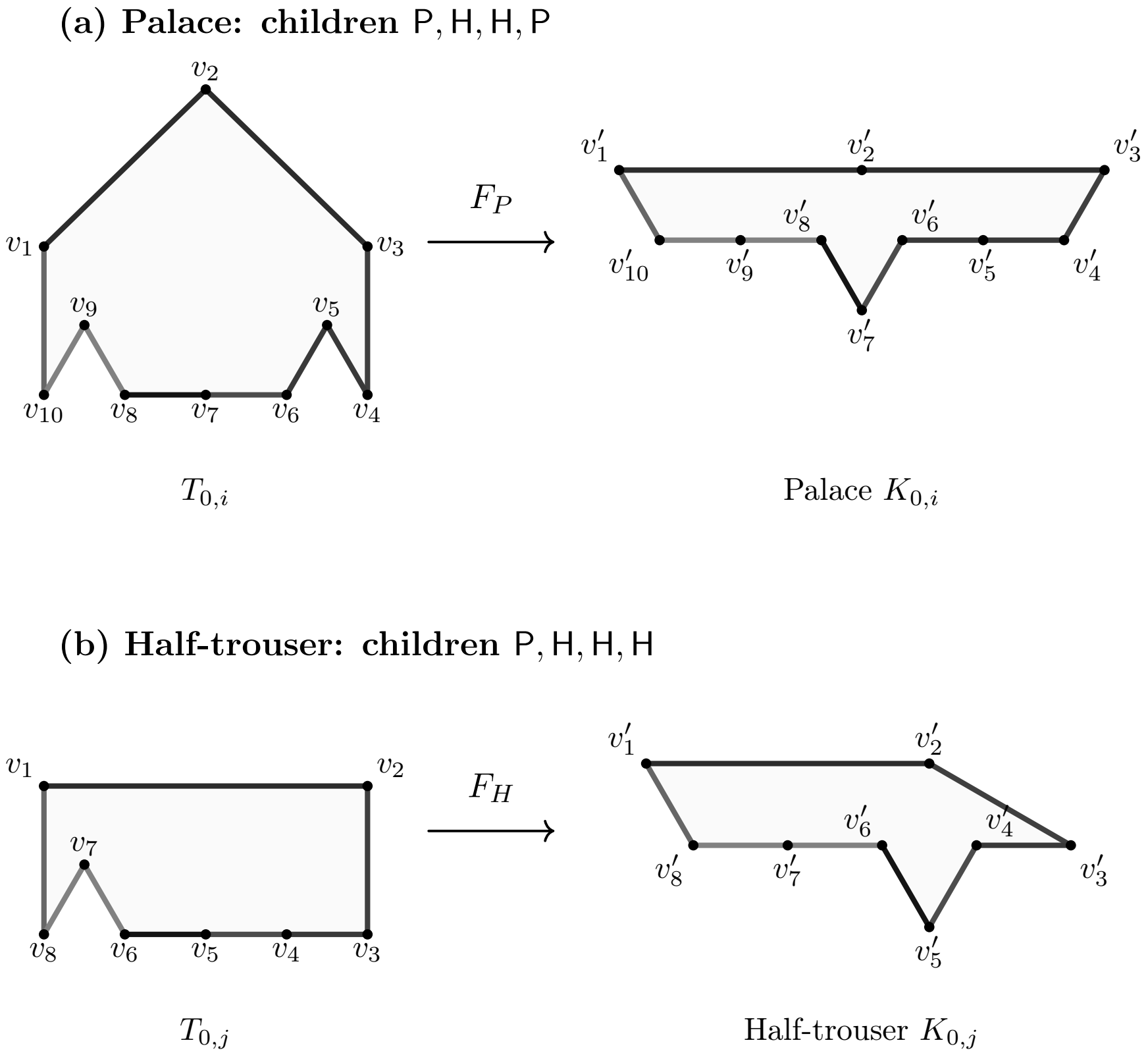
\begin{figure}[htbp]
		\centering
		\resizebox{0.7\linewidth}{!}{%
			\begin{tikzpicture}[x=1cm,y=1cm,line width=1.7pt,line cap=round,line join=round]
				\node[anchor=west,font=\bfseries] at (0,4.12)
				{(a) Palace: children $\mathsf{P},\mathsf{H},\mathsf{H},\mathsf{P}$};
				
				\begin{scope}
					\coordinate (a) at (0,1.65);
					\coordinate (b) at (3.6,1.65);
					\coordinate (m) at (1.8,3.397059);
					\coordinate (v0) at (0,0);
					\coordinate (v1) at (.9,0);
					\coordinate (v2) at (1.8,0);
					\coordinate (v3) at (2.7,0);
					\coordinate (v4) at (3.6,0);
					\coordinate (z1) at (.45,.776471);
					\coordinate (z4) at (3.15,.776471);
					
					\fill[black!2] (a)--(m)--(b)--(v4)--(z4)--(v3)--(v2)--(v1)--(z1)--(v0)--cycle;
					\draw[violet!85!black] (a)--(m)--(b);
					\draw[gray!80!black] (a)--(v0);
					\draw[magenta!60!black] (b)--(v4);
					\draw[orange!85!black] (v0)--(z1)--(v1);
					\draw[blue!70!black] (v1)--(v2);
					\draw[teal!85!black] (v2)--(v3);
					\draw[red!75!black] (v3)--(z4)--(v4);
					
					\foreach \vname/\vnum/\vpos in {
						a/1/left,m/2/above,b/3/right,v4/4/below,z4/5/above,
						v3/6/below,v2/7/below,v1/8/below,z1/9/above,v0/10/below}{
						\node[circle,fill=black,inner sep=1.15pt] at (\vname) {};
						\node[font=\small,inner sep=2pt,\vpos] at (\vname) {$v_{\vnum}$};
					}
					\node[font=\small,inner sep=2pt] at (1.8,-1.1) {$T_{0,i}$};
				\end{scope}
				
				\draw[->,thick] (4.28,1.7)--(5.68,1.7) node[midway,above=5pt] {$F_P$};
				
				\begin{scope}[shift={(6.4,2.5)},scale=.9]
					\coordinate (a) at (0,0);
					\coordinate (b) at (6,0);
					\coordinate (m) at (3,0);
					\coordinate (v0) at (.5,-.8660254);
					\coordinate (v1) at (2.5,-.8660254);
					\coordinate (v2) at (3,-1.7320508);
					\coordinate (v3) at (3.5,-.8660254);
					\coordinate (v4) at (5.5,-.8660254);
					\coordinate (z1) at (1.5,-.8660254);
					\coordinate (z4) at (4.5,-.8660254);
					
					\fill[black!2] (a)--(b)--(v4)--(v3)--(v2)--(v1)--(v0)--cycle;
					\draw[violet!85!black] (a)--(b);
					\draw[gray!80!black] (a)--(v0);
					\draw[magenta!60!black] (b)--(v4);
					\draw[orange!85!black] (v0)--(v1);
					\draw[blue!70!black] (v1)--(v2);
					\draw[teal!85!black] (v2)--(v3);
					\draw[red!75!black] (v3)--(v4);
					
					\foreach \vname/\vnum/\vpos in {
						a/1/above left,m/2/above,b/3/above right,v4/4/below right,z4/5/below,
						v3/6/above right,v2/7/below,v1/8/above left,z1/9/below,v0/10/below left}{
						\node[circle,fill=black,inner sep=1.15pt] at (\vname) {};
						\node[font=\small,inner sep=2pt,\vpos] at (\vname) {$v_{\vnum}'$};
					}
				\end{scope}
				\node[font=\small,inner sep=2pt] at (9.1,-1.1) {Palace $K_{0,i}$};
				
				\begin{scope}[shift={(0,-6.0)}]
					\node[anchor=west,font=\bfseries] at (0,3.2)
					{(b) Half-trouser: children $\mathsf{P},\mathsf{H},\mathsf{H},\mathsf{H}$};
					
					\coordinate (a) at (0,1.65);
					\coordinate (b) at (3.6,1.65);
					\coordinate (v0) at (0,0);
					\coordinate (v1) at (.9,0);
					\coordinate (v2) at (1.8,0);
					\coordinate (v3) at (2.7,0);
					\coordinate (v4) at (3.6,0);
					\coordinate (z1) at (.45,.776471);
					
					\fill[black!2] (a)--(b)--(v4)--(v3)--(v2)--(v1)--(z1)--(v0)--cycle;
					\draw[violet!85!black] (a)--(b);
					\draw[gray!80!black] (a)--(v0);
					\draw[magenta!60!black] (b)--(v4);
					\draw[orange!85!black] (v0)--(z1)--(v1);
					\draw[blue!70!black] (v1)--(v2);
					\draw[teal!85!black] (v2)--(v3);
					\draw[red!75!black] (v3)--(v4);
					
					\foreach \vname/\vnum/\vpos in {
						a/1/above left,b/2/above right,v4/3/below,v3/4/below,
						v2/5/below,v1/6/below,z1/7/above,v0/8/below}{
						\node[circle,fill=black,inner sep=1.15pt] at (\vname) {};
						\node[font=\small,inner sep=2pt,\vpos] at (\vname) {$v_{\vnum}$};
					}
					\node[font=\small,inner sep=2pt] at (1.8,-1.1) {$T_{0,j}$};
					
					\draw[->,thick] (4.28,1.15)--(5.68,1.15) node[midway,above=5pt] {$F_H$};
					
					\begin{scope}[shift={(6.7,1.9)},scale=1.05]
						\coordinate (a) at (0,0);
						\coordinate (b) at (3,0);
						\coordinate (v0) at (.5,-.8660254);
						\coordinate (v1) at (2.5,-.8660254);
						\coordinate (v2) at (3,-1.7320508);
						\coordinate (v3) at (3.5,-.8660254);
						\coordinate (v4) at (4.5,-.8660254);
						\coordinate (z1) at (1.5,-.8660254);
						
						\fill[black!2] (a)--(b)--(v4)--(v3)--(v2)--(v1)--(v0)--cycle;
						\draw[violet!85!black] (a)--(b);
						\draw[gray!80!black] (a)--(v0);
						\draw[magenta!60!black] (b)--(v4);
						\draw[orange!85!black] (v0)--(v1);
						\draw[blue!70!black] (v1)--(v2);
						\draw[teal!85!black] (v2)--(v3);
						\draw[red!75!black] (v3)--(v4);
						
						\foreach \vname/\vnum/\vpos in {
							a/1/above left,b/2/above,v4/3/below right,v3/4/above right,
							v2/5/below,v1/6/above left,z1/7/below,v0/8/below left}{
							\node[circle,fill=black,inner sep=1.15pt] at (\vname) {};
							\node[font=\small,inner sep=2pt,\vpos] at (\vname) {$v_{\vnum}'$};
						}
					\end{scope}
					\node[font=\small,inner sep=2pt] at (9.1,-1.1) {Half-trouser $K_{0,j}$};
				\end{scope}

			\end{tikzpicture}%
		}
		\setlength{\abovecaptionskip}{14pt}
		\caption{Construction of $F_P$ and $F_H$}
		\label{koch:fig:edges}
	\end{figure}
		
		Then we can map each $T_{n,m}$ to $K_{n,m}$ by adding scaling maps(we may omit some translations, rotations and reflections),
		\[
		A^1_{n,m}:T_{n,m} \to T_{0,k}, \quad (s,t)\mapsto \left(4^{n}s, \left({\frac94}\right)^n t\right),
		\]
		
		\[
		A^2_{n,m}:K_{0,k} \to K_{n,m}, \quad (x,y)\mapsto (3^{-n}x,3^{-n}y),\\		
		\]
		\[
		F_{n,m}=A^2_{n,m} \circ F_P \circ A^1_{n,m} \quad \text{or} \quad A^2_{n,m} \circ F_H \circ A^1_{n,m}.
		\]
		
		We then have
		
		\[
		|DF_{n,m}|<|DA^{2}_{n,m}|(|DF_P|+|DF_H|)|DA^1_{n,m}|\lesssim \frac{4^n}{3^n},\quad J_{F_{n,m}}=1 \quad \text{almost everywhere}.
		\]

		As we have already defined the maps $F_{n,m}$ to be piecewise linear on each side, they will agree on the boundary. So we can piece them together to get a map $F:(0,12)\times(0,17)\to K\setminus S$, where $S$ is the six-point star.
		
		Recalling that $|T_{n,m}|=|K_{n,m}|\sim 9^{-n}$,
		\[
		\| DF\|_{L^p}^p
		=\sum_{i,j}\int_{T_{i,j}}
		\lvert D(F_{i,j})\rvert^p\,dx
		\lesssim\sum_{n=1}^{\infty}
		\left(\frac{4}{3}\right)^{np}
		\left(\frac{1}{9}\right)^n 4^n.
		\]
		
		The series converges whenever \(p<1/\alpha\), and hence \(F\in W^{1,p}\).
		Finally we can find $r<R$ such that $|T(0,R)|=|K|$ and $|T(0,r)|=|S|$, where $T(0,R)$ means an equilateral triangle of diameter $R$ and center $0$. Construct a measure-preserving mapping from $T(0,R)\setminus T(0,r)$ to $(0,12)\times(0,17)$ that has constant speed on the inner boundary, and a measure-preserving mapping from $T(0,r)$ to $S$ that has constant speed on the boundary, then piece them together to get a measure-preserving homeomorphism from a disk to the Koch snowflake domain.
	\end{proof}
	
\section{A domain whose boundary has positive measure}
	
	Recall that if $p>n$, mappings in $W^{1,p}(\mathbb R^n;\mathbb R^n)$ satisfy the Lusin $(N)$ condition.
	\begin{proof}[Proof of Theorem~\ref{bd}]
	Suppose, towards a contradiction, that
	\[
	f\in W^{1,p}(B;\mathbb R^n),
	\quad p>n.
	\]
	Since $B$ is a Sobolev extension domain,
	there exists
	\[
	Ef\in W^{1,p}(\mathbb R^n;\mathbb R^n)
	\]
	whose restriction to $B$ equals $f$.
	We take the continuous representative of $Ef$.
	
	For $p>n$, Sobolev mappings satisfy the Lusin $(N)$ condition. Therefore,
	 \[
	\mathcal L^n(\partial B)=0
	\quad\Longrightarrow\quad
	\mathcal L^n\bigl(Ef(\partial B)\bigr)=0.
	\]
	
	We claim that
	\[
	\partial\Omega\subset Ef(\partial B).
	\]
	Indeed, fix $y\in\partial\Omega$ and choose
	$y_k\in\Omega$ with $y_k\to y$.
	Writing $x_k=f^{-1}(y_k)$, we may pass to a subsequence such that
	\[
	x_k\to x\in\overline{B}.
	\]
	Continuity gives $Ef(x)=y$.
	If $x\in\mathbb B$, then $y=f(x)\in\Omega$,
	a contradiction. Hence $x\in\partial\mathbb B$,
	which proves the claim.
	
	Consequently,
	\[
	0<\mathcal L^n(\partial\Omega)
	\leq
	\mathcal L^n\bigl(Ef(\partial B)\bigr)
	=0,
	\]
	which is a contradiction. Thus
	\[
		f\notin W^{1,p}( B;\mathbb R^n)
		\quad\text{for every }p>n.
	\]

	For the second assertion, it is a routine to construct a fat Cantor set.

	Let $K\subset(1/4,3/4)^{n-1}$ be a compact, perfect, nowhere dense
	Cantor set with $\mathcal L^{n-1}(K)>0$, and let $\{Q_j\}$ be a
	Whitney decomposition of $(1/4,3/4)^{n-1}\setminus K$.
	For each $j$, let $a_j$ be the center of $Q_j$ and $R_j$ one
	quarter of its side length. Then
	\[
	\sum_j R_j^{n-1}<\infty,
	\quad
	K\subset\overline{\{a_j:j\geq1\}}.
	\]
	Indeed, the first assertion follows from the disjointness of the
	cube interiors. The second follows from the properties of the Whitney decomposition and that the complement of $K$ is dense.
	
	Consider
	\[
	h(x)=\sum_j(R_j-|x-a_j|_\infty)_+,
	\quad
	U=\{(x,y):x\in(0,1)^{n-1},\ -h(x)<y<1\}.
	\]
	The supports of the summands are disjoint, and $h$ is
	$1$-Lipschitz in the maximum norm. Thus $U$ is a bounded
	Lipschitz domain bi-Lipschitz equivalent to $(0,1)^n$.
	
	For $R,L>0$, let
	\[
	\Delta_R=\{(x,y)\in\mathbb R^{n-1}\times\mathbb R:
	-R<y<0, \quad |x|_\infty<y+R\},
	\quad
	y_0=R(e^{-L/R}-1).
	\]
	On $\Delta_R$, consider the map
	\[
	T_{R,L}(x,y)=
	\begin{cases}
		\displaystyle
		\left(
		\left(\frac{y+R}{R}\right)^{1/(n-1)}x,\,
		R\log\frac{y+R}{R}
		\right),
		& y_0\leq y<0,\\[1.2ex]
		\displaystyle
		\left(
		e^{-L/((n-1)R)}x,\,
		-L-R+e^{L/R}(y+R)
		\right),
		& -R<y<y_0.
	\end{cases}
	\]
	The two formulas agree at $y=y_0$, and $T_{R,L}$ extends
	continuously as the identity on the base $y=0$.
	It is injective, with
	\[
	\{0\}\times(-L,0)
	\subset T_{R,L}(\Delta_R)
	\subset(-R,R)^{n-1}\times(-L-R,0).
	\]
	Direct calculation gives $J_{T_{R,L}} \equiv 1$ and
	\begin{equation}\label{finger}
		\begin{aligned}
			\int_{\Delta_R}|DT_{R,L}|^n
			&\leq C(n)\left(
			R^n\int_{y_0}^0\frac{dy}{y+R}
			+e^{nL/R}\int_{-R}^{y_0}(y+R)^{n-1}\,dy
			\right)\\
			&\leq C(n)(R^{n-1}L+R^n),
		\end{aligned}
	\end{equation}
	where $C(n)$ depends only on $n$.
	
	Let $\Delta_j=(a_j,0)+\Delta_{R_j}$, and take
	\[
	\psi(x,y)=
	\begin{cases}
		(x,y), & (x,y)\in U,\ y\geq0,\\
		(a_j,0)+T_{R_j,1}(x-a_j,y),
		& (x,y)\in\Delta_j.
	\end{cases}
	\]
	$\psi$ is injective and therefore a homeomorphism
	onto the bounded domain $\Omega_0=\psi(U)$.
	By \eqref{finger},
	\[
	J_\psi=1\quad\text{almost everywhere in }U,
	\quad
	\int_U|D\psi|^n
	\leq C_n\left(1+\sum_j(R_j^{n-1}+R_j^n)\right)<\infty.
	\]
	Thus $\psi\in W^{1,n}(U,\mathbb R^n)$.
	
	Finally, $\{a_j\}\times(-1,0)\subset\Omega_0$ for every $j$,
	whereas $\Omega_0\cap(K\times(-1,0))=\varnothing$.
	Since $K\subset\overline{\{a_j:j\geq1\}}$, it follows that
	\begin{equation}\label{dense}
		K\times(-1,0)\subset\partial\Omega_0,
	\end{equation}
	and consequently
	\begin{equation}\label{eq2}
		\mathcal L^n(\partial\Omega_0)
		\geq\mathcal L^{n-1}(K)>0.
	\end{equation}
	Again we can invoke Lemma~\ref{mainlemma} and do some scaling to get the asserted
	map $f:B\to\Omega$.
\end{proof}

\medskip

\textbf{Acknowledgements. }Part of this work was carried out during the author's visit to Charles University in Prague, supported by Beihang University. The author is deeply grateful to Professor Stanislav Hencl for his invaluable guidance and to Professor Zheng Zhu for carefully reading the manuscript and providing many helpful suggestions. The author also wishes to thank Charles University for its hospitality.
\medskip

\textbf{Declaration of Generative AI Use. }The author used ChatGPT (OpenAI) to explore proof strategies in several parts of this paper, namely to propose the construction presented in Example 4.5, to generate an initial proof of Lemma 5.1, and to obtain some ideas for the construction in Section~6. The author subsequently checked the proof in detail and verified the construction, revising and simplifying the arguments and adding further details. The author takes full responsibility for the mathematical correctness and the entire content of this paper.

\bibliographystyle{plain}
\bibliography{ref}

@article{DM,
	author  = {Dacorogna, B. and Moser, J.},
	title   = {On a partial differential equation involving the Jacobian determinant},
	journal = {Ann. Inst. H. Poincar\'e Anal. Non Lin\'eaire},
	volume  = {7},
	number  = {1},
	year    = {1990},
	pages   = {1--26}
}

@misc{Lombardini,
	author        = {Lombardini, L.},
	title         = {Fractional perimeter from a fractal perspective},
	year          = {2016},
	eprint        = {1603.06088},
	archivePrefix = {arXiv},
	url           = {https://arxiv.org/abs/1603.06088v1},
	note          = {Version 1, Section~3.3, equation~(3.11)}
}

@book{HK,
	author    = {Hencl, S. and Koskela, P.},
	title     = {Lectures on Mappings of Finite Distortion},
	year      = {2014},
	series    = {Lecture Notes in Mathematics},
	volume    = {2096},
	publisher = {Springer},
	address   = {Cham},
	isbn      = {978-3-319-03172-9},
	doi       = {10.1007/978-3-319-03173-6}
}

@book{F,
	author    = {Federer, H.},
	title     = {Geometric Measure Theory},
	year      = {1969},
	series    = {Die Grundlehren der Mathematischen Wissenschaften},
	volume    = {153},
	publisher = {Springer-Verlag},
	address   = {New York},
	pages     = {xiv+676},
	mrnumber  = {0257325}
}

@misc{KW,
	author       = {Kazaniecki, K. and Wojciechowski, M.},
	title        = {Trace operator on von {Koch}'s snowflake},
	year         = {2024},
	howpublished = {arXiv:1903.01100v3}
}

@book{C,
	author    = {Ciarlet, P. G.},
	title     = {Mathematical Elasticity. Volume {I}: Three-Dimensional Elasticity},
	series    = {Studies in Mathematics and Its Applications},
	volume    = {20},
	publisher = {North-Holland},
	address   = {Amsterdam},
	year      = {1988},
	isbn      = {9780444702593}
}

@article{Moser,
	author  = {Moser, J.},
	title   = {On the volume elements on a manifold},
	journal = {Transactions of the American Mathematical Society},
	volume  = {120},
	number  = {2},
	pages   = {286--294},
	year    = {1965},
	doi     = {10.1090/S0002-9947-1965-0182927-5}
}

@book{EG,
	author    = {Evans, L. C. and Gariepy, R. F.},
	title     = {Measure Theory and Fine Properties of Functions},
	edition   = {Revised},
	series    = {Textbooks in Mathematics},
	publisher = {CRC Press},
	address   = {Boca Raton, FL},
	year      = {2015}
}

@article{B,
	author  = {Ball, J. M.},
	title   = {Global invertibility of {Sobolev} functions and the interpenetration of matter},
	journal = {Proceedings of the Royal Society of Edinburgh Section A: Mathematics},
	volume  = {88},
	number  = {3-4},
	pages   = {315--328},
	year    = {1981},
	doi     = {10.1017/S030821050002014X}
}

@article{KT2007,
	author  = {Koskela, P. and Takkinen, J.},
	title   = {Mappings of finite distortion: formation of cusps},
	journal = {Publicacions Matem{\`a}tiques},
	volume  = {51},
	number  = {1},
	pages   = {223--242},
	year    = {2007},
	doi     = {10.5565/PUBMAT_51107_10}
}

@article{T2007,
	author  = {Takkinen, J.},
	title   = {Mappings of finite distortion: formation of cusps {II}},
	journal = {Conformal Geometry and Dynamics},
	volume  = {11},
	pages   = {207--218},
	year    = {2007},
	doi     = {10.1090/S1088-4173-07-00170-1}
}

@article{KT2010a,
	author  = {Koskela, P. and Takkinen, J.},
	title   = {Mappings of finite distortion: formation of cusps {III}},
	journal = {Acta Mathematica Sinica, English Series},
	volume  = {26},
	number  = {5},
	pages   = {817--824},
	year    = {2010},
	doi     = {10.1007/s10114-010-7565-1}
}

@article{KT2010b,
	author  = {Koskela, P. and Takkinen, J.},
	title   = {A note to ``{Mappings} of finite distortion:
	formation of cusps {II}''},
	journal = {Conformal Geometry and Dynamics},
	volume  = {14},
	pages   = {184--189},
	year    = {2010},
	doi     = {10.1090/S1088-4173-2010-00211-0}
}

@article{IOZ2021a,
	author  = {Iwaniec, T. and Onninen, J. and Zhu, Z.},
	title   = {Creating and flattening cusp singularities by
	deformations of bi-conformal energy},
	journal = {The Journal of Geometric Analysis},
	volume  = {31},
	number  = {3},
	pages   = {2331--2353},
	year    = {2021},
	doi     = {10.1007/s12220-019-00351-8}
}

@article{IOZ2021b,
	author  = {Iwaniec, T. and Onninen, J. and Zhu, Z.},
	title   = {Singularities in {$L^p$}-quasidisks},
	journal = {Annales Fennici Mathematici},
	volume  = {46},
	number  = {2},
	pages   = {1053--1069},
	year    = {2021},
	doi     = {10.5186/aasfm.2021.4665}
}

@inproceedings{Saalfeld2001,
	author    = {Saalfeld, A.},
	title     = {Area-preserving piecewise affine mappings},
	booktitle = {Proceedings of the Seventeenth Annual Symposium
	on Computational Geometry},
	year      = {2001},
	pages     = {90--95},
	publisher = {Association for Computing Machinery},
	doi       = {10.1145/378583.378631}
}

@article{Ball1977Convexity,
	author  = {Ball, J. M.},
	title   = {Convexity conditions and existence theorems in nonlinear elasticity},
	journal = {Archive for Rational Mechanics and Analysis},
	year    = {1977},
	volume  = {63},
	number  = {4},
	pages   = {337--403},
	doi     = {10.1007/BF00279992},
	url     = {https://doi.org/10.1007/BF00279992}
}

@article{EvansGariepy1999PartialRegularity,
	author  = {Evans, L. C. and Gariepy, R. F.},
	title   = {On the partial regularity of energy-minimizing, area-preserving maps},
	journal = {Calculus of Variations and Partial Differential Equations},
	year    = {1999},
	volume  = {9},
	number  = {4},
	pages   = {357--372},
	doi     = {10.1007/s005260050145},
	url     = {https://doi.org/10.1007/s005260050145}
}

@article{LeTallecOden1981Pressure,
	author  = {Le Tallec, P. and Oden, J. T.},
	title   = {Existence and characterization of hydrostatic pressure in finite deformations of incompressible elastic bodies},
	journal = {Journal of Elasticity},
	year    = {1981},
	volume  = {11},
	number  = {4},
	pages   = {341--357},
	doi     = {10.1007/BF00058078},
	url     = {https://doi.org/10.1007/BF00058078}
}

@article{LeDret1985Constitutive,
	author  = {Le Dret, H.},
	title   = {Constitutive laws and existence questions in incompressible nonlinear elasticity},
	journal = {Journal of Elasticity},
	year    = {1985},
	volume  = {15},
	number  = {4},
	pages   = {369--387},
	doi     = {10.1007/BF00042529},
	url     = {https://doi.org/10.1007/BF00042529}
}

\end{document}